\documentclass[11pt,a4paper]{article}
\usepackage{iftex}
\usepackage[margin=26mm,headheight=15pt]{geometry}
\ifPDFTeX
\usepackage[T1]{fontenc}
\usepackage[utf8]{inputenc}
\fi
\usepackage{lmodern,microtype,amsmath,amssymb,mathtools,amsthm,mathrsfs}
\usepackage{booktabs,array,longtable,enumerate,xcolor}
\definecolor{primary}{RGB}{20,50,115}
\usepackage{tikz-cd}
\usepackage[colorlinks=true,linkcolor=primary,citecolor=primary,urlcolor=primary,bookmarksnumbered=true]{hyperref}
\usepackage{bookmark}
\newcommand{\wt}{\operatorname{wt}}
\newcommand{\CH}{\operatorname{CH}}
\newcommand{\sho}{\mathcal{O}}
\newcommand{\bc}{\mathbb C}
\newcommand{\bz}{\mathbb Z}
\newcommand{\QQ}{\mathbb Q}
\newcommand{\RG}{\mathrm{R}\Gamma}
\newcommand{\bp}{\mathbb P}
\newcommand{\GG}{\mathbb G}
\newcommand{\SHom}{\mathcal{H}\!om}
\newcommand{\RHom}{\mathrm{R}\!\operatorname{Hom}}

\newcommand{\SEnd}{\mathcal{E}\!nd}
\newcommand{\E}{\mathcal{E}}
\newcommand{\F}{\mathcal{F}}
\newcommand{\G}{\mathcal{G}}
\newcommand{\B}{\mathcal{B}}

\newcommand{\T}{\mathcal{T}}
\newcommand{\N}{\mathcal{N}}
\newcommand{\C}{\mathcal{C}}

\DeclareMathOperator{\Hom}{Hom}
\DeclareMathOperator{\Ext}{Ext}
\DeclareMathOperator{\End}{End}
\DeclareMathOperator{\rk}{rk}
\DeclareMathOperator{\Pic}{Pic}
\DeclareMathOperator{\Gr}{Gr}
\DeclareMathOperator{\NS}{NS}
\DeclareMathOperator{\ch}{ch}
\DeclareMathOperator{\td}{td}
\DeclareMathOperator{\Spec}{Spec}
\DeclareMathOperator{\Sym}{Sym}
\DeclareMathOperator{\coker}{coker}
\DeclareMathOperator{\im}{Im}
\DeclareMathOperator{\Fitt}{Fitt}
\DeclareMathOperator{\length}{length}

\DeclareMathOperator{\Supp}{Supp}
\DeclareMathOperator{\Hilb}{Hilb}

\DeclareMathOperator{\GL}{GL}

\DeclareMathOperator{\codim}{codim}
\DeclareMathOperator{\diag}{diag}

\newcommand{\Id}{\operatorname{Id}}
\DeclareMathOperator{\id}{Id}
\DeclareMathOperator{\Lie}{Lie}

\newtheorem{theorem}{Theorem}[section]
\newtheorem{proposition}[theorem]{Proposition}
\newtheorem{lemma}[theorem]{Lemma}
\newtheorem{corollary}[theorem]{Corollary}
\theoremstyle{definition}

\theoremstyle{remark}
\newtheorem{remark}[theorem]{Remark}

\numberwithin{equation}{section}
\allowdisplaybreaks[1]

\hypersetup{
  pdftitle={Quiver representations on K3 surfaces},
  pdfsubject={Moduli of sheaves on K3 surfaces, Kronecker quiver
representations, projective models in genus 10 and 15, and embedded
deformations}
}

\title{\textbf{Quiver representations on K3 surfaces}}
\author{Junyu Meng}
\date{}

\begin{document}
\maketitle

\begin{abstract}
We study families of representations of the $m$-Kronecker quiver
of dimension vector $(2,3)$ on four series of primitively polarized K3
surfaces $(S,h)$, of genera $g_{\mathrm A}=6m-12$, $g_{\mathrm B}=6m-8$, $g_{\mathrm C}=6m-3$, and $g_{\mathrm D}=6m+1$ for $m\ge3$. This gives rise to embeddings of these four series of K3 surfaces into the Kronecker quiver moduli space $X_m$ when $\Pic(S)=\bz.h$ and $m\ge3$ in Series~\textup{A}, $m\ge4$ in Series~\textup{B} and~\textup{C}, or $m\ge8$ in Series~\textup{D}. Then we show that for $m$ big enough, all four series of K3 surfaces can actually be embedded into the sixfold $X_3$ and thus into the Hilbert scheme of length-3 subschemes of $\bp^2$. For the endpoint $m=3$ of Series~\textup{A}, \textup{B} and~\textup{C}, we directly construct projective models of general polarized K3 surfaces of genera $g=6,10,15$ inside the sixfold $X_3$. In particular, this implies that the moduli space $\mathscr M_{15}$ is unirational and O'Grady's generalized Franchetta conjecture holds for $g=15$. Finally, we compare the embedded K3 surfaces with Mukai's constructions in genera $6,10,12,16$ and remark on the genera $18$ and $21$ cases.
\end{abstract}

\begingroup
\small
\endgroup
\section{Introduction}\label{r:introduction}

Let $(S,h)$ be a complex projective K3 surface equipped with a primitive ample
line bundle $h$ of degree $h^2=2g-2$. A central problem in the geometry of K3
surfaces, initiated by Saint-Donat \cite{SaintDonat} in low genus and vastly
developed by Mukai \cite{FM,Muk88,Muk92,Muk16}, is to construct explicit
projective models of $(S,h)$ inside some fixed ambient varieties.
Such constructions can be approached from two dual
perspectives:
\begin{enumerate}[\textup{(}a\textup{)}]
\item \emph{The intrinsic perspective.} Starting from a K3 surface $(S,h)$, one constructs some special slope-stable vector bundles and uses their global sections or spaces of homomorphisms to define a classifying morphism from $S$ into a Grassmannian, a homogeneous space or a quiver moduli space. The core technical task is to show that the classifying morphism separates both closed points and tangent directions.
\item \emph{The extrinsic perspective.} Starting from a fixed Fano variety $X$, one selects a globally generated vector bundle $\mathcal V_0$ of rank $\dim X-2$ with $\det\mathcal V_0\simeq\omega_X^*$, and realizes $S$ as the zero locus $Z(\sigma)$ of a general global section $\sigma\in H^0(X,\mathcal V_0)$. Here the main difficulty is to choose the variety $X$ and the vector bundle $\mathcal V_0$ carefully such that a general polarized K3 surface of a certain genus can arise in this construction as the zero locus $Z(\sigma)$.
\end{enumerate}
These two perspectives are related to each other. On the one hand, if one can construct canonical embeddings of (very) general K3 surfaces $S$ of a certain genus into a fixed ambient variety from the intrinsic perspective, then it is promising to realize such K3 surfaces as the zero loci of general global sections of certain vector bundles on this ambient variety. On the other hand, if a suitable ambient variety $X$ can be found, it usually admits some tautological vector bundles whose restrictions to the K3 surfaces would actually fit into the intrinsic perspective.

The purpose of this paper is twofold.

First we develop the intrinsic perspective systematically in the case where the ambient variety is the Kronecker quiver moduli space
\[
 X_m = K^m_{(2,3)}, \qquad m\ge 3,
\]
parameterizing stable representations of the $m$-Kronecker quiver with dimension vector $(2,3)$. From the intrinsic viewpoint, our fundamental object is a family of \emph{quiver representations} on a K3 surface: a pair $(E,F)$ of slope-stable vector bundles on $S$ of ranks three and two, sharing the same determinant $\det E\simeq\det F\simeq\sho_S(h)$, together with an $m$-dimensional subspace of homomorphisms $W^*\subset\Hom_S(F^*,E^*)$ which defines the evaluation morphism $W^*\otimes F^* \to E^*$. This evaluation morphism can be viewed as an algebraic family of pointwise Kronecker quiver representations
\begin{equation}\label{r:evaluation}
 R_s = \bigl[W^*\otimes F_s^* \longrightarrow E_s^*\bigr], \quad s\in S,
\end{equation}
of dimension vector $(2,3)$. Whenever every fiber representation $R_s$ is a stable quiver representation (in the sense of formula~\eqref{f:king}), 
we obtain a classifying morphism $i\colon S\to X_m$ by the universal property of $X_m$. We will show that this classifying morphism is a closed embedding under suitable conditions.

Secondly, we will study the extrinsic perspective based on the knowledge of the intrinsic perspective above. The classifying morphism $S\rightarrow X_m$ is considered to be canonical enough in some cases if the $m$-dimensional subspace $W^*$ is chosen to be the full space of homomorphisms $\Hom_S(F^*,E^*)$. Guided by this intrinsic perspective, we provide the counterpart constructions of projective models of K3 surfaces of genera $6,10,12,15,16$, among which the projective models of genus $15$ K3 surfaces are essentially new and lead to the conclusion that the coarse moduli space $\mathscr M_{15}$ of primitively polarized K3 surfaces is unirational. We also propose new constructions of general polarized K3 surfaces of genera $18,21$ as counterparts.

\subsection{Intrinsic embeddings}\label{r:results}
Recall that the Mukai vector of a coherent sheaf $G$ on $S$ is given by
\[
 v(G) = \ch(G)\sqrt{\td(S)} = (r,c,s) = \left(\rk G,\, c_1(G),\, \rk G +
\frac{c_1(G)^2}{2} - c_2(G)\right),
\]
and the Mukai pairing $\langle(r,c,s),(r',c',s')\rangle = c\cdot c' - rs' - r's$ satisfies $\chi(G,G') = -\langle v(G),v(G')\rangle$. In this article, a stable vector bundle $G$ is called \emph{spherical} if $v(G)^2=-2$, and \emph{isotropic} if $v(G)^2=0$.

Our starting point is the two papers \cite{Muk16,Men26} about projective models of polarized K3 surfaces of genera $16$ and $21$, where a general such K3 surface admits two slope-stable vector bundles, with one of them being spherical and the other one being isotropic.

On the ambient Fano manifold $X_m$ (of dimension $6m-12$, Picard group $\Pic(X_m)=\bz. L$, and Fano index $m$), we have a normalized universal family of quiver representations $W^*\otimes\mathcal F^*\to\mathcal E^*$. The dual bundles $\mathcal E$ and $\mathcal F$ of the normalized universal bundles $\E^*,\F^*$ have ranks $3$ and $2$, and their determinants $\det\mathcal E\simeq\det\mathcal F\simeq L$ are equal to the ample generator of $\Pic(X_m)$.
To match these invariants on a polarized K3 surface $(S,h)$ with $\Pic(S)=\bz .h$, we require a stable rank-three bundle $E$ and a stable rank-two bundle $F$ with $c_1(E)=c_1(F)=h$ such that each bundle is either spherical or isotropic and their Euler pairing satisfies $\chi(E,F) = -\langle v(E),v(F)\rangle = m$:
\begin{equation}\label{r:four-series-pairing}
 v(E)^2, v(F)^2 \in \{-2,0\}, \qquad \langle v(E),v(F)\rangle = -m.
\end{equation}
These numerical constraints admit exactly four solutions for each integer $m\ge3$:
\begin{equation}\label{r:series}
\begin{array}{c|c|c|c|c}
 \text{Series} & g & v_E:=v(E) & v_F:=v(F) & \text{Roles of }(E,F)\\ \hline
 \mathrm A & 6m-12  & (3,h,2m-4) & (2,h,3m-6) & E\text{ spherical},\ F\text{ spherical}\\
 \mathrm B & 6m-8   & (3,h,2m-3) & (2,h,3m-4) & E\text{ isotropic},\ F\text{ spherical}\\
 \mathrm C & 6m-3   & (3,h,2m-1) & (2,h,3m-2) & E\text{ spherical},\ F\text{ isotropic}\\
 \mathrm D & 6m+1   & (3,h,2m)   & (2,h,3m)   & E\text{ isotropic},\ F\text{ isotropic}.
\end{array}
\end{equation}
For the first few values of $m$, the corresponding genera $g=1+h^2/2$ are:
\[
\begin{array}{c|rrrrrr}
 m & 3 & 4 & 5 & 6 & 7 & 8\\ \hline
 g_{\mathrm A} & \textbf{6}  & \textbf{12} & \textbf{18} & 24 & 30 & 36\\
 g_{\mathrm B} & \textbf{10} & \textbf{16} & 22 & 28 & 34 & 40\\
 g_{\mathrm C} & \textbf{15} & \textbf{21} & 27 & 33 & 39 & 45\\
\end{array}
\]
Note that the $m=4$ case in Series~B recovers the numerical invariants in Mukai's projective models of genus sixteen K3 surfaces \cite{Muk16}.

\paragraph{Full-arrow construction.}
Assume that $\Pic(S)=\bz. h$. The space of homomorphisms $\Hom_S(F^*,E^*)$ for any pair of stable bundles $(E,F)$ satisfying the constraints in Table~\eqref{r:series} (with the correct genus $g$ of the polarized K3 surface as prescribed) must be $m$-dimensional (see Proposition~\ref{f:extvanish}). We pick $W^*$ to be the whole homomorphism space $\Hom_S(F^*,E^*)$ and obtain the evaluation morphism $$F^*\otimes W^*\rightarrow E^*,  \qquad \qquad    \bigl(W^* = \Hom_S(F^*,E^*),\bigr)$$
which we refer to as the \emph{full-arrow construction}.
Our first main theorem establishes that in the appropriate ranges of $m$, the full-arrow construction defines a family of stable representations of the $m$-Kronecker quiver of dimension vector $(2,3)$ and gives rise to an embedding into the quiver moduli space $X_m$ for every choice of such $(E,F)$.

\begin{theorem}[Proposition~\ref{f:stability} and Theorem~\ref{f:embedding}]\label{r:thm-uniform}
Let $(S,h)$ be a polarized K3 surface with $\Pic(S)=\bz. h$ belonging to any of Series~\textup{A}--\textup{D} of Table~\eqref{r:series}, with the following restriction on $m$:
\begin{equation}\label{r:embedding-ranges}
\begin{array}{c|c}
 \text{Series} & \text{full-arrow construction}\\ \hline
 \mathrm A & m\ge 3\\
 \mathrm B,\mathrm C & m\ge 4\\
 \mathrm D & m\ge 8.
\end{array}
\end{equation}
Let $E$ and $F$ be any stable vector bundles on $S$ with Mukai vectors $v_E$ and $v_F$ as in Table~\eqref{r:series}, and set $W^*=\Hom(F^*,E^*)$. Then for every point $s\in S$, the pointwise Kronecker quiver representation $R_s$ in \eqref{r:evaluation} is stable. Fixing an identification of $W^*$ with the arrow space of the $m$-Kronecker quiver, the induced classifying morphism
\[
 i\colon S \hookrightarrow X_m = K^m_{(2,3)}
\]
is a closed embedding satisfying $i^*\mathcal E\simeq E$, $i^*\mathcal F\simeq F$, and $i^*L\simeq\sho_S(h)$. 
\end{theorem}

\paragraph{Three-arrow construction.}  Similar to projecting a subvariety of $\bp^m$ to smaller projective subspaces, or using a linear subsystem of a very ample divisor to define a morphism to smaller projective spaces, we also investigate the behavior of subsystems of the full-arrow construction, which is related to smaller quiver moduli spaces. We still assume that $\Pic(S)=\bz.h$.

For a three-dimensional subspace $W_0^*\subset \Hom_S(F^*,E^*)$, we consider the \emph{three-arrow construction} $F^*\otimes W_0^*\rightarrow E^*$, which can be viewed as a family of representations of the $3$-Kronecker quiver of dimension vector $(2,3)$.
Both fiberwise stability of the quiver representations and the separation property (of points and tangent directions) of the classifying morphism could be lost
after the restriction to the three-arrow construction. Nevertheless, for $m$ big enough, we have the following result.

\begin{theorem}[Theorem~\ref{d:projection} and Corollary~\ref{X_3_Hilbert}]\label{r:thm-projection}
Under the assumptions of Theorem~\ref{r:thm-uniform}, suppose that
$m\ge11$ in Series~A and~C, or $m\ge15$ in Series~B and~D.
For a general three-dimensional subspace
$W_0^*\subset\Hom_S(E,F)$, the restricted three-arrow construction induces a closed
embedding $S\hookrightarrow X_3$. This embedding also lifts to a closed embedding
$S\hookrightarrow\Hilb^3(\bp(W_0^*))$ into the Hilbert scheme of length-3 subschemes of $\bp(W_0^*)$.
\end{theorem}

Note that the morphism $S\hookrightarrow\Hilb^3(\bp(W_0^*))$ is considered as the lift with respect to the birational morphism
$\Hilb^3(\bp^2)\to X_3$ contracting the divisor of collinear length-3 subschemes.

\subsection{Extrinsic perspective and projective models}\label{r:equations}
For $m=3,4,5$ in Series~A and $ m=3,4$ in Series~B and~C, we would like to describe the images of the embedded K3 surfaces inside $X_m$ (although the $m=3$ cases for Series~B and~C are not covered in Theorem~\ref{r:thm-uniform}). 

\paragraph{Genus 15.} In Section~\ref{g15c:section}, we study the case $m=3$ for Series~C in detail. In this case, the genus of the polarized K3 surface is equal to $15$, with the rank $3$ bundle $E$ being spherical and the rank $2$ bundle $F$ being isotropic.

Over the Fano sixfold $X_3$, let $\mathcal G$ be the kernel of the twisted universal representation $\mathcal F^*\otimes W^*\otimes L\rightarrow\mathcal E^*\otimes L$:
$$0\rightarrow\G\rightarrow \mathcal F^*\otimes W^*\otimes L\rightarrow \mathcal E^*\otimes L\rightarrow0 .$$
In fact, this rank 3 vector bundle $\G$ is another important bundle over $X_3$, because there exists an involution $\rho\colon X_3\to X_3$ in \cite[Proposition~6.2]{Men24}, which fixes $\F$ but exchanges the two vector bundles $\mathcal E$ and $\mathcal G$.

The adjoint of the first nonzero map in the short exact sequence above gives us a morphism $\F\rightarrow \G^*\otimes W^*\otimes L=\Lambda^2\G\otimes W^*$, where the last equality comes from the fact that $\det \G=\det\E =L$. For any choice of a two-dimensional subspace $P\subset W$, the induced map $j_P\colon\mathcal F\to\Lambda^2\mathcal G\otimes P^*$ is a subbundle inclusion everywhere on $X_3$ (see Lemma~\ref{lem:pencil-injective}), which defines a globally generated rank-four quotient bundle $\B_P$ fitting into the following short exact sequence:
\begin{equation}\label{r:quotient15}
 0 \longrightarrow \mathcal F \xrightarrow{\ j_P\ } \Lambda^2\mathcal G\otimes P^* \longrightarrow \mathcal B_P \longrightarrow 0.
\end{equation}
Note that $\det\mathcal B_P\simeq L^3$, which is equal to the anticanonical divisor of $X_3$. The bundle $\B_P$ depends on the choice of the two-dimensional subspace $P\subset W$. However, in the following construction, we can use the transitive action of the algebraic group $\mathrm{PGL}(W)$ on $\Gr(2,W)$ to fix a two-dimensional subspace $P\subset W$, because for any $g\in \mathrm{PGL}(W)$, the pullback via the automorphism $g: X_3\rightarrow X_3$ of the vector bundle $\B_{gP}$ is isomorphic to $\B_{P}$. 

\begin{theorem}[Theorem~\ref{g15c:main} and Corollary~\ref{one-fixed-P0}]\label{r:thm-ambient}
Fix a plane $P\subset W$. The zero locus $Z(\sigma)$ of a general global section $\sigma\in H^0(X_3,\B_P)$ is a smooth K3 surface $S$ with primitive polarization
$h=L|_S$ of degree $28$. The resulting rational map
\[
 \bp H^0(X_3,\B_P)\simeq\bp^{27}\dashrightarrow\mathscr M_{15}
\]
is dominant, where $\mathscr M_{15}$ is the coarse moduli space of primitively polarized K3 surfaces of genus $15$. On a general zero locus $S$, the restricted vector bundles $E=\E|_S$ and
$F=\F|_S$ are $h$-slope-stable with Mukai vectors $(3,h,5)$ and $(2,h,7)$
respectively, and the composition of the maps $W^*\rightarrow\Hom_{X_3}(\F^*,\E^*)\rightarrow\Hom_S(F^*,E^*)$ is an isomorphism.
\end{theorem}

Although the theorem is stated for a single $P\subset W$, the proof involves taking the whole deformation family parameterized by all the choices of $(P,\sigma)$ into account. The proof of the above theorem is similar to the proof for the genus 21 case in \cite{Men26}: the main ingredients are the calculation of a lot of cohomological information using Teleman quantization in Appendix~\ref{sec:strata} and showing that the Kodaira--Spencer map of the whole deformation family is of rank $19$ in Proposition~\ref{prop:kodaira-spencer}. The main difference in the proof is that the cutting bundle $\B_P$ is not obtained as the descent of some $\textbf G$-linearized vector bundle over the representation space $\textbf R$. Nevertheless, $\B_P$ can be interpreted as the descent of a $\textbf G$-equivariant complex of vector bundles over $\textbf R$ (see \eqref{eq:res-reflected} and \eqref{eq:Bstar-refl}), and Teleman quantization still applies in this setting.




Based on our construction of the projective models for genus $15$ K3 surfaces, we have the following corollary.
\begin{corollary}[Corollaries~\ref{cor:unirational} and~\ref{franchetta}]
    The coarse moduli space $\mathscr{M}_{15}$ of primitively polarized K3 surfaces of genus $15$ is unirational and O'Grady's generalized Franchetta conjecture in \cite[Section 5]{Franchetta} holds for $g = 15$.
\end{corollary}

In fact, the first part of the corollary follows immediately from Theorem~\ref{r:thm-ambient}, whereas the last statement follows from Lu's criterion \cite{Lu} and the fact that $X_3$ is rational.

\paragraph{Other genera.}
In Section~\ref{rem:lowgenus}, we describe the projective models related to the cases $m=3,4,5$ for
Series~A,  and the cases $m=3,4$ for Series~B and~C. Their constructions are summarized as in the following table. 
\begin{table}[htbp]\centering\small
\begin{tabular}{@{}cccc l@{}}
\toprule
Series&Genus&Ambient space&Fano index&Cutting Bundle\\
\midrule
A&6 &$X_3$&3 &$\E\oplus L^{\otimes 2}$\\
A&12&$X_4$&4&$\E^{\oplus3}\oplus L$\\
A&18&$X_5$&5&$\E\oplus\ker(W^*\otimes\E\to\F)$\\
B&10&$X_3$&3 &$\F\oplus L^{\oplus2}$\\
B&16&$X_4$&4&$\E^{\oplus2}\oplus\F^{\oplus2}$\\
C&21&$X_4$&4&$\ker(W^*\otimes\F\to\Lambda^2\E)^{\oplus2}$\\
\bottomrule
\end{tabular}
\end{table}

There have been explicit projective models of K3 surfaces of these genera in \cite{Muk88,Muk92,Muk16,Men26} and \cite[Theorem~10]{Muk06}.
In fact, the genus $16$ projective model here is exactly the same as in Mukai's construction \cite{Muk16}. Moreover, the construction for the genus $12$ case was also remarked on in \cite[Section 8]{Muk16}, for which we supply some details as complements. 

We show that a general polarized K3 surface of genus $6$ or $10$ arises in the corresponding constructions listed above by linking our constructions with Mukai's original constructions in \cite{Muk88}, using the result in \cite{FaenziV5} and an observation in \cite{MM24} respectively. Finally, we propose two new projective models of polarized K3 surfaces of genera $18,21$ different from the previous constructions in \cite{Muk92} and \cite{Men26} and leave the details to further work.

\paragraph{Acknowledgement.} The author would like to thank Laurent Manivel and Jieao Song for discussions.

\paragraph{AI disclosure.} The author conjectured the four series of embeddings based on previous work experience. Large language models were used to assist in the proof of the conjecture and in the search for some of the counterparts (i.e. the projective models) related to the conjectured embeddings. Large language models were also used to polish the exposition in the article. The author takes full responsibility
for the correctness of the contents in this article.

\section{Kronecker quiver moduli spaces and the four Mukai series}\label{f:foundations}
In this section, we recall several basic facts of Kronecker quiver moduli spaces and introduce the four series of bundle pairs $(E,F)$ on K3 surfaces.


\subsection{Kronecker quiver spaces \texorpdfstring{$X_m$}{}}\label{f:quiver}
We will restrict our attention to the fine moduli space of stable representations of the $m$-Kronecker quiver with dimension vector $(2,3)$. The reader may consult \cite{Reincke,FRS} for references.

Let $W^*$ be a complex vector space of dimension $m\ge3$, which is called the \emph{arrow space} and fix complex vector spaces $U$ and $V$ of dimensions $\dim
U=2$ and $\dim V=3$. An \emph{$m$-arrow Kronecker quiver representation} of dimension
vector $(\dim(U),\dim(V))=(2,3)$ with arrow space $W^*$ is a linear map
\begin{equation}\label{f:representation}
 a\colon W^*\otimes U \longrightarrow V.
\end{equation}
Choosing a basis
$w^*_1,\dots,w^*_m$ of $W^*$, we can represent $a$ as an $m$-tuple $(a_1,\dots,a_m)$
of $3\times 2$ matrices, which is the traditional way of defining representations of the $m$-Kronecker quiver. A morphism between two quiver representations $a,a'\in\mathbf
R:=\Hom(W^*\otimes U,V)$ consists of the data $(g_U,g_V)\in \End(U)\times\End(V)$ such that the following diagram commutes:
\[
\begin{tikzcd}[column sep=large, row sep=large]
W^* \otimes U
  \arrow[r, "a"]
  \arrow[d, "\mathrm{Id}_{W^*}\otimes g_U"']
& V \arrow[d, "g_V"] \\
W^* \otimes U
  \arrow[r, "a'"']
& V .
\end{tikzcd}
\]
We use the notation $\Hom_{kQ}(a,a')$ to denote the space of morphisms from $a$ to $a'$. By definition, $\Hom_{kQ}(a,a')$ fits into the following exact sequence:
\begin{equation}\label{comparing_quiver_rep}
    0\rightarrow \Hom_{kQ}(a,a')\rightarrow \Hom(U,U) \oplus\Hom(V,V)\rightarrow \Hom(W^*\otimes U,V),
\end{equation}
where the last map sends $(g_U,g_V)$ to $g_V\circ a-a'\circ(\mathrm{Id}_{W^*}\otimes g_U) $.
Two representations $a,a'\in\mathbf
R$ are said to be isomorphic if there exists a tuple $(g_U,g_V)$ belonging to $\Hom_{kQ}(a,a')\cap\bigl(\GL(U)\times \GL(V)\bigr)$, or equivalently, $a$ and $a'$ lie in the same orbit of
$\GL(U)\times\GL(V)$ acting by $(g_U,g_V)\cdot a = g_V\circ
a\circ(\id_{W^*}\otimes g_U^{-1})$.

A \emph{subrepresentation} of $a$ is a pair of vector subspaces $(U',V')$ with $U'\subset U$ and $V'\subset V$ such that $a(W^*\otimes U')\subset V'$. To construct a moduli space parameterizing quiver representations, we introduce the stability parameter $\theta=(3,-2)$ as in \cite{FRS}.
A representation $a\in\mathbf R$ is \emph{$\theta$-semistable} (respectively, \emph{$\theta$-stable}) if every nonzero proper subrepresentation $(U',V')$ satisfies
\[
 \theta(U',V') := 3\dim U' - 2\dim V' \le 0 \qquad (\text{respectively, } <0).
\]
Because $\gcd(2,3)=1$, the equation $3\dim U'-2\dim V'=0$ has no integral
solutions with $0\le\dim U'\le 2$ and $0\le\dim V'\le 3$ other than $(0,0)$
and $(2,3)$. Thus $\theta$-semistability and $\theta$-stability coincide in our setting. Moreover, this stability condition can be translated into saying that there is no subrepresentation of dimension vector $(1,1)$ or $(2,2)$, i.e. 
\begin{equation}\label{f:king}
 a(W^*\otimes U)=V \qquad\text{and}\qquad \dim a(W^*\otimes\ell)\ge 2
\quad\text{for every line }\ell\subset U.
\end{equation}

Let $\mathbf R^{\mathrm s}\subset\mathbf R$ denote the Zariski open locus of stable representations. By \eqref{f:king}, a representation $a\in\mathbf R$ is unstable if and only if either $a(W^*\otimes U)$ is contained in a plane $V_2\subset V$, or there exist lines $\ell_U\subset U$ and $\ell_V\subset V$ such that $a(W^*\otimes\ell_U)\subset\ell_V$. For a fixed plane $V_2\in\Gr(2,V)\simeq\bp^2$, the condition $a(W^*\otimes U)\subset V_2$ imposes $2m$ independent linear equations on $\mathbf R$, so the union over all planes $V_2\in\Gr(2,V)$ has codimension at least $2m-2$ in $\mathbf R$. For a fixed pair of lines $(\ell_U,\ell_V)\in\bp(U)\times\bp(V)\simeq\bp^1\times\bp^2$, the condition $a(W^*\otimes\ell_U)\subset\ell_V$ imposes $2m$ independent linear equations on $\mathbf R$, so the union over all pairs of lines has codimension at least $2m-3$ in $\mathbf R$. Hence
\begin{equation}\label{codimenUNstable}
    \codim_{\mathbf R}(\mathbf R\setminus\mathbf R^{\mathrm s}) \ge 2m-3 \ge 3 \qquad\text{for all } m\ge3. 
\end{equation}

The diagonally embedded multiplicative group
$\GG_m=\{(t\id_U,t\id_V):t\in\bc^*\}$ acts trivially on $\mathbf R$, so
the effective structure group that acts on $\mathbf R$ is the twelve-dimensional reductive group
\[
 \textbf{G} = \bigl(\GL(U)\times\GL(V)\bigr)/\GG_m.
\]
By Schur's lemma for stable quiver representations, the stabilizer of every $a\in\mathbf
R^{\mathrm s}$ in $\textbf{G}$ is trivial, which
means that $\textbf{G}$ acts freely on $\mathbf R^{\mathrm s}$. King's theorem
\cite[Proposition~3.1 and Theorem~4.1]{King} therefore constructs the fine
moduli space of stable representations as the geometric quotient
\[
 X_m = K^m_{(2,3)} = \mathbf R^{\mathrm s}/\textbf{G},
\]
where the quotient map
$\pi_{\textbf{G}}\colon\mathbf R^{\mathrm s}\to X_m$ is a principal $\textbf{G}$-bundle in the
\'etale (and analytic) topology. Consequently, $X_m$ is a smooth algebraic variety of
dimension
\begin{equation}\label{f:dimension}
 \dim X_m = \dim\mathbf R - \dim \textbf{G} =6m-12.
\end{equation}
Moreover, because the Kronecker quiver is acyclic, $X_m$ is projective
over $\Spec\bc$. The nonemptiness of $X_m$ follows from the estimate \eqref{codimenUNstable}.


Viewing $U$ and $V$ as trivial $\bigl(\GL(U)\times\GL(V)\bigr)$-equivariant
vector bundles on $\mathbf R^{\mathrm s}$, we observe that they do not descend
directly to $X_m$ because the diagonal scalar subgroup $\GG_m$ acts on them
with weight $+1$. To cancel this weight and obtain universal bundles
on $X_m$, we twist $V$ and $U$ by the one-dimensional character $\det U\otimes(\det V)^{-1}$ (on which
$\GG_m$ acts with weight $2-3=-1$). Consequently, the $\mathbf G$-equivariant bundles
\begin{equation}\label{f:tautological}
 \mathcal E^* := V\otimes\det U\otimes(\det V)^{-1}, \qquad
 \mathcal F^* := U\otimes\det U\otimes(\det V)^{-1}, \qquad
 L := (\det V)^{\otimes 2}\otimes(\det U)^{\otimes(-3)}
\end{equation}
descend by Kempf's lemma to universal vector bundles $\mathcal E^*$ (of rank
$3$), $\mathcal F^*$ (of rank $2$) and $L$ (of rank $1$) on $X_m$. A direct calculation yields
\begin{equation}\label{f:common-determinant}
 \det\mathcal E \simeq \det\mathcal F \simeq L.
\end{equation}
The twist of the tautological morphism $W^*\otimes U\to V$ on $\mathbf
R^{\mathrm s}$ by $\det U\otimes(\det V)^{-1}$ descends to a universal family of quiver representations
\begin{equation}\label{f:positive-arrows}
 W^*\otimes\mathcal F^*\longrightarrow \mathcal E^*
\end{equation}
on $X_m$ satisfying the following universal property, and we usually call $\F^*,\E^*$ the universal bundles.

\noindent\textbf{Universal property.}
Let $T$ be a scheme of finite type over $\bc$, and let $E_T$
and $F_T$ be vector bundles on $T$ of ranks $3$ and $2$
respectively, satisfying $\det E_T\cong\det F_T$.
Suppose that we are given a bundle morphism
\[
a_T\colon W_T^*\otimes F_T^*\longrightarrow E_T^*,
\]
where $W_T^*$ is an $m$-dimensional vector space, such that
the induced fiber representation of the $m$-Kronecker quiver
at every closed point of $T$ is stable.

Then for every choice of an isomorphism
$\iota\colon W^*\xrightarrow{\sim}W_T^*$, there exists a
unique morphism $f\colon T\to X_m$ together with isomorphisms
\[
f^*\mathcal E\cong E_T,\qquad
f^*\mathcal F\cong F_T
\]
under which the pullback of the universal representation
$W^*\otimes\mathcal F^*\longrightarrow\mathcal E^*$
coincides with $a_T\circ(\iota\otimes\mathrm{Id}_{F_T^*})$.

\vspace{1.5em}
Let us record the Picard group and the canonical bundle of $X_m$.
Because $\mathbf R\setminus\mathbf R^{\mathrm s}$ has codimension at least $3$ (for $m\ge 3$)
in the affine space $\mathbf R$, every line bundle on $X_m$ can be obtained as the descent of a trivial line bundle over $\textbf R^{\mathrm s}$ equipped with some $\textbf{G}$-linearization. This identifies $\Pic(X_m)$ with the character group (viewed as the group of one-dimensional representations) $\chi(\textbf{G}) = \{(\det U)^{\otimes a}\otimes(\det V)^{\otimes b} \ | \ 2a+3b=0\} = \bz. L$,
and the GIT construction actually shows that the generator $L$ is ample. Finally, the
principal $\textbf{G}$-bundle morphism $\pi_{\textbf{G}}\colon\mathbf R^{\mathrm s}\to X_m$ gives rise to the
following resolution of the tangent bundle $T_{X_m}$:
\begin{equation}\label{tangentbundle}
     0 \longrightarrow \sho_{X_m}\longrightarrow \SEnd(\mathcal
E)\oplus\SEnd(\mathcal F) \longrightarrow W\otimes\mathcal
E^*\otimes\mathcal F \longrightarrow T_{X_m} \longrightarrow 0,
\end{equation}
where the first several bundle morphisms are simply the global version of the maps in \eqref{comparing_quiver_rep} for $a=a'$ (note that $\Hom_{kQ}(a,a)=\bc$ by Schur's lemma for stable quiver representations).
Since $\det(\SEnd\mathcal E)\simeq\det(\SEnd\mathcal F)\simeq\sho_{X_m}$ and
$\det(\mathcal E^*\otimes\mathcal F) \simeq (\det\mathcal
E)^{-2}\otimes(\det\mathcal F)^3 \simeq L$, taking determinants across the
four-term sequence yields
\begin{equation}\label{f:picard-canonical}
 \Pic(X_m) = \bz. L, \qquad -K_{X_m} = \det T_{X_m} = mL.
\end{equation}
In particular, $X_m$ is a smooth Fano manifold of dimension $6m-12$, Picard number $1$, and Fano index $m$.

\subsection{Special vector bundles on K3 surfaces}

Let $(S,h)$ be a polarized K3 surface of genus $g=1+h^2/2$. Throughout
Section~\ref{f:foundations} and Section~\ref{f:uniform-embedding}, we assume that $S$ has Picard rank one:
\begin{equation}\label{f:picard-one}
 \Pic(S) = \bz .h.
\end{equation}
For any torsion-free coherent sheaf $G$ on $S$ of rank $r=\rk G>0$ and first
Chern class $c_1(G)=dh$ ($d\in\bz$), we define its \emph{normalized slope} by
\[
 \mu(G) := \frac{c_1(G)\cdot h}{r\,h^2} = \frac{d}{r} \in \QQ.
\]
We will call $(r,d)$ the \emph{rank-degree pair} of $G$.
We say that $G$ is \emph{slope-stable} (respectively, \emph{slope-semistable})
if every nonzero proper subsheaf $G'\subset G$ with $0<\rk G'<\rk G$ satisfies
$\mu(G')<\mu(G)$ (respectively, $\mu(G')\le\mu(G)$).
Note that when $\gcd(r ,d)=1$, no proper
subsheaf can have slope equal to $\mu(G)$, so slope-semistability, Gieseker
semistability, Gieseker stability, and slope-stability all coincide.

For a torsion-free coherent sheaf $G$ on $S$, we can define its Mukai vector 
\begin{align*}
 v(G) &:= \ch(G)\sqrt{\td(S)} = (\rk(G),c_1(G),s(G))\in H^0(S,\bz)\oplus\NS(S)\oplus H^4(S,\bz),\\  &\mathrm{where } \ s(G) := \rk(G) + \frac{c_1(G)^2}{2} - c_2(G),
 \end{align*}
 together with the symmetric bilinear pairing compatible with the Euler pairing:
 \begin{align*}
 \langle(\rk(G),c_1(G),s(G)),(\rk(G'),c_1(G'),s(G'))\rangle &:= c_1(G)\cdot c_1(G') - \rk(G)s(G') - \rk(G')s(G),
 \\ \chi(G,G') &= -\langle v(G),v(G')\rangle,
\end{align*}
where $\chi(G,G')=\sum_{i=0}^2(-1)^i\dim\Ext^i_S(G,G')$ and $c_2(G)\in\bz$ denotes the degree of the second Chern class. The assignment $G\mapsto v(G)$ is additive on short exact sequences. Note that the skyscraper sheaf $k(s)$ of a closed point $s\in S$ has Mukai vector $\mathbf p := v(k(s)) = (0,0,1)$, and the structure sheaf $\sho_S$ has Mukai vector $v(\sho_S)=(1,0,1)$.

If $G$ is a slope-stable torsion-free sheaf on $S$, then $G$ is simple ($\Hom_S(G,G)=\bc$), and Serre duality with $\omega_S\simeq\sho_S$ gives $\Ext^2_S(G,G)\simeq\Hom_S(G,G)^*=\bc$. Consequently, we obtain the fundamental lower bound on the self-pairing of the Mukai vector of any
slope-stable sheaf:
\begin{equation}\label{f:stable-square}
 v(G)^2 = -\chi(G,G) = \dim\Ext^1_S(G,G) - 2 \ge -2.
\end{equation}
A slope-stable sheaf $G$ is called \emph{spherical} if $v(G)^2=-2$ (equivalently, $\Ext^1_S(G,G)=0$
) and \emph{isotropic} if $v(G)^2=0$ (equivalently, $\dim\Ext^1_S(G,G)=2$). 

Guided by the dual universal bundles $(\mathcal E,\mathcal F)$ on the Kronecker quiver moduli space $X_m$, we seek on $(S,h)$ a slope-stable rank-three bundle $E$ and a slope-stable rank-two bundle $F$ with $c_1(E)=c_1(F)=h$, such that their Mukai vectors $v_E:=v(E)=(3,h,s(E))$ and $v_F:=v(F)=(2,h,s(F))$ satisfy
\begin{equation}\label{f:four-series-pairing}
 v(E)^2, v(F)^2 \in \{-2,0\}, \qquad \langle v(E),v(F)\rangle = -m.
\end{equation}
There are four numerical possibilities as summarized in the four series in the following table:
\begin{equation}\label{f:families}
\begin{array}{c|c|c|c|c|c}
 \text{Series} & g & h^2 & v_E=v(E) & v_F=v(F) & (v_E^2,v_F^2)\\ \hline
 \mathrm A & 6m-12 & 12m-26 & (3,h,2m-4) & (2,h,3m-6) & (-2,-2)\\
 \mathrm B & 6m-8  & 12m-18 & (3,h,2m-3) & (2,h,3m-4) & (0,-2)\\
 \mathrm C & 6m-3  & 12m-8  & (3,h,2m-1) & (2,h,3m-2) & (-2,0)\\
 \mathrm D & 6m+1  & 12m    & (3,h,2m)   & (2,h,3m)   & (0,0).
\end{array}
\end{equation}
In all four rows of \eqref{f:families}, the Mukai vectors satisfy $\langle v_E,v_F\rangle = -m$ and
\begin{equation}\label{f:numerical-pairing}
 v_E^2 + v_F^2 = \begin{cases}
 -4, & \text{in Series A},\\
 -2, & \text{in Series B and C},\\
 0,  & \text{in Series D}.
 \end{cases}
\end{equation}

\begin{proposition}\label{f:existence}
Let $m\ge3$ and let $(S,h)$ be a polarized K3 surface with $\Pic(S)=\bz. h$ and genus as prescribed in any row of \eqref{f:families}. Then the corresponding moduli spaces
$M_S(v_E)$ and $M_S(v_F)$ of stable sheaves are both nonempty, and every such stable sheaf $E$ or $F$ is locally free and slope-stable. Moreover, whenever $v(E)^2=-2$ or $v(F)^2=-2$, the corresponding stable sheaf $E$ or $F$ is unique.
\end{proposition}
\begin{proof}
Since $\Pic(S)=\bz .h$ and both Mukai vectors $v_E$ and
$v_F$ are primitive, the polarization $h$ is generic with
respect to both vectors. By Yoshioka's nonemptiness theorem
\cite[Theorem~0.1(1)]{Yosh} and the standard deformation
theory of stable sheaves on K3 surfaces
\cite[Chapter~10, Proposition~1.11 and Corollary~2.1]{Huy16},
the moduli spaces $M_S(v_E)$ and $M_S(v_F)$ are nonempty
smooth projective varieties of dimensions $v_E^2+2$ and
$v_F^2+2$ respectively.


To prove that every $G\in M_S(v_E)\cup M_S(v_F)$ is locally free, consider the
canonical inclusion of $G$  into its reflexive
hull $G^{**}$, which is locally free because $S$ is a smooth surface.
$$0\to G\to G^{**}\to G^{**}/G\to 0.$$ 
The quotient sheaf $G^{**}/G$ is supported on a zero-dimensional subscheme of length
$\ell:=\length(G^{**}/G)\ge 0$. Intersecting any subsheaf of $G^{**}$ with $G$ would 
preserve the rank and first Chern class, so $G^{**}$ is also slope-stable.
Additivity of the Mukai vector gives
\begin{equation}\label{f:defect-square}
 v(G^{**}) = v(G) + \ell\mathbf p \quad\Longrightarrow\quad v(G^{**})^2 =
v(G)^2 - 2(\rk G)\ell.
\end{equation}
Since $\rk G\in\{2,3\}$ and $v(G)^2\in\{-2,0\}$, any $\ell\ge 1$ would yield
$v(G^{**})^2 \le 0 - 2\cdot 2\cdot 1 = -4 < -2$ and violate
\eqref{f:stable-square} for the stable bundle $G^{**}$. Thus $\ell=0$ and
$G=G^{**}$ is locally free.

Finally, if $G_1$ and $G_2$ are slope-stable bundles with the same Mukai vector $v$ with $v^2=-2$, then $\chi(G_1,G_2)=-\langle v,v\rangle=2$, so $\dim\Hom_S(G_1,G_2)+\dim\Ext^2_S(G_1,G_2)\ge 2$. By Serre duality, $\Hom_S(G_1,G_2)$ and $\Hom_S(G_2,G_1)$ cannot both vanish. However, a nonzero homomorphism between slope-stable bundles of the same rank and determinant must have full generic rank and its determinant is a nonzero section of $\sho_S$, hence such a homomorphism must be an isomorphism. This shows that $G_1\simeq G_2$.
\end{proof}

We record two lemmas from \cite{Yoshioka} that will be used repeatedly later. The following is \cite[Lemma 2.1]{Yoshioka}. Recall that we have made the assumption $\Pic(S)=\bz.h$.

\begin{lemma}\label{f:adjacent}
Let $L_0$ and $H_0$ be slope-stable torsion-free sheaves on $S$ of ranks $r,s$
and first Chern classes $ah,bh$ ($a,b\in\bz$). Assume that $L_0$ is locally
free and $rb-sa=1$. Then any nonsplit extension sheaf $G$ fitting into the short exact sequence
\begin{equation}\label{f:adjacent-extension}
 0 \longrightarrow L_0 \longrightarrow G \longrightarrow H_0 \longrightarrow 0
\end{equation}
is slope-stable. In particular, if $(v(L_0)+v(H_0))^2 < -2$, then $\Ext^1_S(H_0,L_0)=0$.
\end{lemma}
By an \emph{elementary modification at finitely many points} of a bundle
$H_0$, we mean the kernel $J=\ker(H_0\twoheadrightarrow Z)$ of a surjection
onto a zero-dimensional sheaf $Z$. Such a sheaf $J$ is torsion-free with the
same rank and determinant as $H_0$, and remains slope-stable because every
subsheaf of $J$ is also a subsheaf of $H_0$. We have the following lemma, which is a special case of the general result in \cite[Corollary 2.2]{Yoshioka}.

\begin{lemma}\label{f:universal-extension}
Let $(E,F)$ be a stable pair from any of the four rows of \eqref{f:families}, take
either $(L_0,H_0)=(E,F)$ or $(L_0,H_0)=(F^*,E^*)$, and let $J\subset
H_0$ be a subsheaf such that $H_0/J$ has finite length. Set $\mathcal
X:=\Ext^1_S(J,L_0)$ and $\nu:=\dim\mathcal X$. If $\nu>0$, then the universal
extension sheaf $\widetilde G$ fitting into the universal extension sequence
\begin{equation}\label{f:universal-sequence}
 0 \longrightarrow L_0\otimes\mathcal X^* \longrightarrow \widetilde G
\longrightarrow J \longrightarrow 0
\end{equation}
induced by the identity element $\id_{\mathcal X}\in\mathcal
X\otimes\mathcal X^*\simeq\Ext^1_S(J,L_0\otimes\mathcal X^*)$ is
slope-stable.
\end{lemma}

Using Lemma~\ref{f:adjacent}, we now establish the vanishing of all higher extension groups between $E$ and $F$, prove that the dimension of $\Hom_S(E,F)$ is equal to $m$, and verify that both vector bundles $E$ and $F$ are globally generated.

\begin{proposition}\label{f:extvanish}
Let $m\ge3$, and let $(E,F)$ be a stable bundle pair on $(S,h)$ from any of
Series~\textup{A}--\textup{D} of \eqref{f:families}. Then
\begin{equation}\label{f:hom-cohomology}
 \Ext^1_S(E,F) = \Ext^2_S(E,F) = 0, \quad \dim\Hom_S(E,F) = m.
\end{equation}
Furthermore, both $E$ and $F$ are globally generated with
$H^1(S,E)=H^2(S,E)=H^1(S,F)=H^2(S,F)=0$, and their spaces of global sections and second
Chern numbers are given by:
\begin{equation}\label{f:sections}
\begin{array}{c|cc|cc}
 \text{Series} & h^0(S,E) & h^0(S,F) & c_2(E) & c_2(F)\\ \hline
 \mathrm A & 2m-1 & 3m-4 & 4m-6 & 3m-5\\
 \mathrm B & 2m   & 3m-2 & 4m-3 & 3m-3\\
 \mathrm C & 2m+2 & 3m   & 4m   & 3m\\
 \mathrm D & 2m+3 & 3m+2 & 4m+3 & 3m+2.
\end{array}
\end{equation}
\end{proposition}
\begin{proof}
Since $\mu(E)=1/3 < \mu(F)=1/2$, slope stability gives $\Hom_S(F,E)=0$, and Serre duality gives $\Ext^2_S(E,F)\simeq\Hom_S(F,E)^*=0$. Moreover, the rank--degree pairs $(3,1)$ and $(2,1)$ satisfy $3\cdot 1 - 2\cdot 1 = 1$. By Lemma~\ref{f:adjacent} and \eqref{f:numerical-pairing}, a nonsplit extension of $F$ by $E$ would be a slope-stable bundle with Mukai vector $v_E+v_F$ of square
\[
 (v_E+v_F)^2 = v_E^2 + v_F^2 + 2\langle v_E,v_F\rangle = v_E^2 + v_F^2 - 2m < -2,
\]
contradicting \eqref{f:stable-square}. Thus $\Ext^1_S(F,E)=0$, and Serre duality gives $\Ext^1_S(E,F)=0$. The 
Riemann--Roch formula now yields $\dim\Hom_S(E,F)=\chi(E,F)=-\langle v_E,v_F\rangle=m$.

Next let $G\in\{E,F\}$ have Mukai vector $v(G)=(r,h,t)$. Because $\mu(G)=1/r>0=\mu(\sho_S)$, slope-stability gives $\Hom_S(G,\sho_S)=0$, so $H^2(S,G)\simeq\Hom_S(G,\sho_S)^*=0$. The rank--degree pairs $(1,0)$ of $\sho_S$ and $(r,1)$ of $G$ satisfy $1\cdot 1 - r\cdot 0 = 1$, and
\[
 \bigl(v(G)+v(\sho_S)\bigr)^2 = v(G)^2 + v(\sho_S)^2 + 2\langle(r,h,t),(1,0,1)\rangle = v(G)^2 - 2 - 2(r+t) < -2
\]
since $v(G)^2\le 0$ and $r+t>0$. Lemma~\ref{f:adjacent} and Serre duality therefore give $H^1(S,G)\simeq\Ext^1_S(G,\sho_S)^*=0$, and the Riemann--Roch formula gives $h^0(S,G)=\chi(\sho_S,G)=r+t$.

To prove that $G$ is globally generated, given an arbitrary $s\in S$ and an arbitrary nonzero linear functional $G_s\twoheadrightarrow k(s)$, we consider the kernel $G'$ of the composition map $G\rightarrow G_{s}\rightarrow k(s)$. Then $G'$ is slope-stable with $v(G')=(r,h,t-1)=v(G)-\mathbf p$, and its slope $1/r$ is still adjacent to $\mu(\sho_S)=0/1$. Since $t\ge 2m-4\ge 2$ for all eight bundles when $m\ge3$, we have
\[
 \bigl(v(G')+v(\sho_S)\bigr)^2 = v(G)^2 - 2t < -2.
\]
Hence $H^1(S,G')\simeq\Ext^1_S(G',\sho_S)^*=0$ by Lemma~\ref{f:adjacent}.
Consequently, the composition map $H^0(S,G)\to G_s \twoheadrightarrow k(s)$ is always surjective,
which means that the evaluation map $H^0(S,G)\otimes\sho_S\to G$ is surjective
at every point $s\in S$. 
\end{proof}

\section{The polarized embedding theorem}\label{f:uniform-embedding}
In this section, we study the family of Kronecker quiver representations  $F^*\otimes \Hom(F^*,E^*)\rightarrow E^*$ on $S$ associated to a Mukai pair $(E,F)$ in any of Series~A--D. By Proposition~\ref{f:extvanish}, $\dim(\Hom(F^*,E^*))=m$ and we will fix a (noncanonical) identification of $\Hom(F^*,E^*)$ with the $m$-dimensional vector space $W^*$ appearing in the definition of the quiver moduli space $X_m$. Over each point $s\in S$, the fiber of the map $F^*\otimes W^*\rightarrow E^*$ can be viewed as a representation $R_s:=[a_{R_s}: F_s^*\otimes W^*\rightarrow E^*_s]$ of the $m$-Kronecker quiver by identifying $F_s^*$ with $U$ and identifying $E_s^*$ with $V$.

In Subsection~\ref{full_arrow_subsection}, we will first prove that every fiber representation $R_s$ is a stable quiver representation in the sense of \eqref{f:king} for $m\ge3$ in Series~\textup{A}, $m\ge4$ in Series~\textup{B} and~\textup{C}, and $m\ge5$ in Series~\textup{D}. By the universal property of the fine quiver moduli space $X_m$, the family of stable quiver representations $F^*\otimes W^*\rightarrow E^*$ induces a map from $S$ to $X_m$, which we prove to be a closed embedding for $m\ge3$ in Series~\textup{A}, $m\ge4$ in Series~\textup{B} and~\textup{C}, or $m\ge8$ in Series~\textup{D}.

In Subsection~\ref{d:projections-section}, we consider a general 3-dimensional subspace of homomorphisms $W_0^*\subset \Hom(F^*,E^*)$ instead of the full space $\Hom(F^*,E^*)$. We show that the three-arrow system $F^*\otimes W_0^*\rightarrow E^*$ also induces a closed embedding of $S$ into $X_3$ when $m$ is big enough. Since the Fano sixfold $X_3$ is known to be birational to $\Hilb^3(\bp^2)$, we can actually embed our K3 surfaces $S$ into the Hilbert scheme of length-3 subschemes of $\bp^2$.

Throughout this section, we assume that $S$ has Picard rank one
$ \Pic(S) = \bz .h$, with $h$ being an ample divisor of degree $2g-2$.

\subsection{Embeddings via full-arrow systems}\label{full_arrow_subsection}
We now prove that the full-arrow family of Kronecker quiver representations $ F^*\otimes W^*\rightarrow E^*$ associated to a Mukai pair $(E,F)$ in any of Series~A--D defines a polarized closed embedding $i\colon S\hookrightarrow X_m$ in the ranges $m\ge3$ for Series~A, $m\ge4$ for Series~B and~C, and $m\ge8$ for Series~D.

We begin by verifying that every fiber representation $R_s=[a_{R_s}: F_s^*\otimes W^*\rightarrow E^*_s]$ ($s\in S$) satisfies both conditions in the stability criterion \eqref{f:king}, i.e.\ $R_s$ does not contain any subrepresentation of dimension vector $(1,1)$ or $(2,2)$, in the ranges $m\ge3$ (Series~A), $m\ge4$ (Series~B and~C), and $m\ge5$ (Series~D).

\begin{proposition}\label{f:stability}
For every $s\in S$, the fiber representation $R_s$ is a stable quiver representation for $m\ge3$ in Series~\textup{A}, $m\ge4$ in Series~\textup{B} and~\textup{C}, and $m\ge5$ in Series~\textup{D}.
\end{proposition}
\begin{proof}
\emph{Step 1: No subrepresentation of dimension vector $(1,1)$.} Fixing an arbitrary $s\in S$ and a nonzero element $0\ne\lambda\in F_s^*$, we need to prove that the image of $\bc.\lambda\otimes W^*\rightarrow E_s^*$ is at least 2-dimensional, or equivalently that the kernel of this map is at most $(m-2)$-dimensional. For that purpose, we form the following elementary modification:
\begin{equation}\label{f:line-modification}
 0 \longrightarrow J \longrightarrow F \xrightarrow{\ \lambda\ } k(s)
\longrightarrow 0.
\end{equation}
The kernel sheaf $J$ is slope-stable of rank $2$ and determinant $h$ (because $F$ is slope-stable), with Mukai vector
$v(J)=v_F-\mathbf p$. Set $\nu:=\dim\Ext^1_S(J,E)$. Applying
$\Hom_S(E,-)$ to \eqref{f:line-modification} and using $\Ext^1_S(E,F)=0$
(Proposition~\ref{f:extvanish}) together with Serre duality yields the exact sequence
\[
 0 \longrightarrow \Hom_S(E,J) \longrightarrow W^*
\xrightarrow{} E_s^* \longrightarrow
\Ext^1_S(J,E)^* \longrightarrow 0.
\]
Hence the kernel of the map $\bc.\lambda\otimes W^*
\xrightarrow{} E_s^*$ is $(m - 3 + \nu)$-dimensional and we only need to prove that $\nu\le 1$.

If $\nu>0$, Lemma~\ref{f:universal-extension} shows that the sheaf $\widetilde G$ fitting into the universal extension sequence $0\to E^{\oplus\nu}\to\widetilde G\to J\to 0$ is slope-stable with Mukai vector $v(\widetilde G)=v_F-\mathbf p+\nu v_E$. Using $\langle v_F,\mathbf p\rangle=-2$, $\langle v_E,\mathbf p\rangle=-3$ and $\langle v_E,v_F\rangle=-m$, we compute
\[
 v(\widetilde G)^2 = (v_F-\mathbf p)^2 + 2\nu\langle v_F-\mathbf p,v_E\rangle
+ \nu^2 v_E^2 = v_F^2 + 4 - 2(m-3)\nu + \nu^2 v_E^2.
\]
Substituting $(v_E^2,v_F^2)$ from \eqref{f:families}, the inequality \eqref{f:stable-square} gives
\begin{equation}\label{f:source-square-bounds}
\begin{array}{c|c}
 \text{Series} & v(\widetilde G)^2 \ge -2 \\ \hline
 \mathrm A & 2 - 2(m-3)\nu - 2\nu^2 \ge -2 \iff \nu(\nu+m-3) \le 2,\\
 \mathrm B & 2 - 2(m-3)\nu \ge -2 \iff (m-3)\nu \le 2,\\
 \mathrm C & 4 - 2(m-3)\nu - 2\nu^2 \ge -2 \iff \nu(\nu+m-3) \le 3,\\
 \mathrm D & 4 - 2(m-3)\nu \ge -2 \iff (m-3)\nu \le 3.
\end{array}
\end{equation}
In Series~A and C with $m\ge3$,  the inequality above immediately forces $\nu\le 1$; and in Series~D with $m\ge5$, $(m-3)\nu\le 3$ forces $\nu\le 1$. In Series~B, $(m-3)\nu\le 2$ with $m-3\ge 1$ still leaves the case $(m,\nu)=(4,2)$ to exclude. Actually, this exceptional case in Series~B for genus 16 K3 surfaces has been treated in \cite{Men25} and we give an alternative proof here as follows. 

Suppose on the contrary that $\nu\ge 2$ in Series~B. The torsion-free sheaf $\widetilde G$ has rank $3\nu+2$ and first Chern class $(\nu+1)h$, so its normalized slope $\mu(\widetilde G)=(\nu+1)/(3\nu+2)$ satisfies $\mu(E)=1/3 < \mu(\widetilde G)$ and $3(\nu+1)-(3\nu+2)=1$. By Lemma~\ref{f:adjacent}, any nonsplit extension of $\widetilde G$ by $E$ must be a slope-stable sheaf of Mukai vector $v(\widetilde G)+v_E = v_F-\mathbf p+(\nu+1)v_E$. By calculation, the self-pairing of this Mukai vector is
 $$\bigl(v(\widetilde G)+v_E\bigr)^2 = 2 - 2(\nu+1)(m-3) \le 2 - 6 = -4 < -2,$$
which leads to a contradiction by \eqref{f:stable-square}. Thus $\Ext^1_S(\widetilde G,E)=0$, and Serre duality
gives $\Ext^1_S(E,\widetilde G)=0$. Since $\mu(\widetilde G)>\mu(E)$,
slope-stability gives $\Hom_S(\widetilde G,E)=0$, hence $\Ext^2_S(E,\widetilde
G)=0$. By Riemann--Roch, we have the equality
\[
 \dim\Hom_S(E,\widetilde G) = \chi(E,\widetilde G) = -\langle v_E, v_F-\mathbf p+\nu v_E\rangle = m - 3 .
\]
On the other hand, the injection $E^{\oplus\nu}\hookrightarrow\widetilde G$
supplies $\nu$ linearly independent homomorphisms $E\to\widetilde G$, which forces
$\nu\le\dim\Hom_S(E,\widetilde G)=m-3$. Combining $\nu\le m-3$ with $(m-3)\nu\le 2$
gives $\nu^2\le 2$, contradicting $\nu\ge 2$. Therefore $\nu\le 1$ in
all four series.

\smallskip\noindent\emph{Step 2: No subrepresentation of dimension vector $(2,2)$.} Any two-dimensional subspace of $E^*_s$ can be defined as the kernel of some nonzero linear functional on $E^*_s$, and thus we would like to show that the composition of $F^*_s\otimes W^*\rightarrow E_s^*$ with any nonzero linear functional on $E^*_s$ is nonzero. Fixing such a linear functional $0\ne u\in E_s$, we consider the following elementary modification of $E^*$:
\[
 0 \longrightarrow J' \longrightarrow E^* \xrightarrow{\ u\ } k(s)
\longrightarrow 0.
\]
Then $J'$ is slope-stable with $v(J')=v(E^*)-\mathbf p$. Set $\nu':=\dim\Ext^1_S(J',F^*)$. Applying $\Hom_S(F^*,-)$ to the above short exact sequence and using $\Hom_S(F^*,E^*)\simeq\Hom_S(E,F)=W^*$ and $\Ext^1_S(F^*,E^*)=0$ yield
\begin{equation}\label{f:point-contraction}
 \dim\{\ker(W^*\xrightarrow{u} F_s)\} = \dim\Hom_S(F^*,J') = m - 2 + \nu'.
\end{equation}
We only need to prove that $\nu'\le1$ in order to show that the map $W^*\xrightarrow{u} F_s$ is nonzero, which is equivalent to saying that the composition of $F^*_s\otimes W^*\rightarrow E_s^*$ with $u:E^*_s\rightarrow \bc$ is nonzero.
If $\nu'>0$, Lemma~\ref{f:universal-extension} shows that the sheaf $\widetilde G'$ fitting into the universal extension sequence $0\to (F^*)^{\oplus\nu'}\to\widetilde G'\to J'\to 0$ is slope-stable with Mukai vector $v(\widetilde G')=v(E^*)-\mathbf p + \nu'v(F^*)$. Using $\langle v(E^*),\mathbf p\rangle=-3$, $\langle v(F^*),\mathbf p\rangle=-2$, and $\langle v(E^*),v(F^*)\rangle=-m$, we compute
\begin{equation}\label{f:target-square-bounds}
\begin{array}{c|c}
 \text{Series} & v(\widetilde G')^2 \ge -2 \\ \hline
 \mathrm A & 4 - 2\nu'(m-2) - 2(\nu')^2 \ge -2 \iff \nu'(\nu'+m-2) \le 3,\\
 \mathrm B & 6 - 2\nu'(m-2) - 2(\nu')^2 \ge -2 \iff \nu'(\nu'+m-2) \le 4,\\
 \mathrm C & 4 - 2\nu'(m-2) \ge -2 \iff (m-2)\nu' \le 3,\\
 \mathrm D & 6 - 2\nu'(m-2) \ge -2 \iff (m-2)\nu' \le 4.
\end{array}
\end{equation}
These inequalities force $\nu'\le 1$ in the stated ranges ($m\ge3$ in Series~A, $m\ge4$ in Series~B and~C, and $m\ge5$ in Series~D), which is what we want.
\end{proof}

By Proposition~\ref{f:stability}, the family of stable representations
$F^*\otimes W^*\rightarrow E^*$ defines a morphism $i\colon S\to X_m$ (by the universal property of $X_m$) such that the pullback of $\mathcal{E},\mathcal{F}$ differs from $E,F$ only up to a common twist. Because $\det\mathcal{E}=\det\mathcal{F}=L$ and $\det E=\det F=\sho_S(h)$, we must have the 
pullback formulas:
$i^*\mathcal E\simeq E$, $i^*\mathcal F\simeq F$ and $i^*L\simeq\sho_S(h)$. In
particular, since $h$ is ample on the projective surface $S$, the morphism $i$ cannot
contract any curve and is therefore a finite morphism onto its image.

\paragraph{Strategy.} In order to show that the morphism $i:S\rightarrow X_m$ is a closed embedding, we need to show that $i$ separates points and tangent vectors. In Series~D, where both bundles are isotropic, we establish the closed immersion for $m\ge8$ by a separate 
argument (Proposition~\ref{f:D-no-length-two}). In Series~A, B and~C, where at least one of $(E,F)$ is spherical, the underlying idea of the proof is that, for each point $[M]$ in the image $i(S)\subset X_m$, the scheme-theoretical inverse image $i^{-1}([M])$ can be described as the degeneracy locus of a bundle morphism whose cokernel is a slope-stable torsion-free sheaf.

More precisely, let $[M]=[a_M\colon W^*\otimes U\to V]\in X_m$ be any stable quiver representation. This $M$ can be interpreted as a constant family of quiver representations over $S$ by viewing $U$ and $V$ as trivial bundles $U\otimes \sho_S$ and $V\otimes \sho_S$. Recall that $R_s$ denotes the quiver representation corresponding to the point $i(s)\in X_m$ for any $s\in S$, i.e.\ the fiber quiver representation $F_s^*\otimes W^*\rightarrow E_s^*$. It is then natural to consider the following bundle morphisms defined in a similar way as the last morphism in \eqref{comparing_quiver_rep} with $\{a,a'\}=\{M, R_s\}$
\begin{equation}
\begin{aligned}
    \beta^1_M: (F\otimes U)\oplus(E\otimes V)&\rightarrow W\otimes F\otimes V,\\
        \beta^2_M: (U^*\otimes F^*)\oplus(V^*\otimes E^*)&\rightarrow W\otimes U^*\otimes E^*,
\end{aligned}
\end{equation}
the kernels of whose fiber maps at a point $s\in S$ are equal to $\Hom_{kQ}( R_s,M)$ and $\Hom_{kQ}(M, R_s)$ respectively. Note that in view of the stability of $M$ and $R_s$, these kernel spaces are either zero or one-dimensional, and whenever the kernels are nonzero, we must have $M\cong R_s$ and thus $i(s)=[M]\in X_m$. Since the map $i:S\rightarrow X_m$ is finite, the inverse image $i^{-1}([M])$ is finite and the morphisms $\beta^1_M,\beta^2_M$ are injective as morphisms between sheaves. The cokernels of $\beta^1_M,\beta^2_M$ are torsion-free, because they are locally free outside finitely many points and the Auslander--Buchsbaum formula shows that the cokernels do not admit torsion subsheaves with isolated supports.

In Series~A, B and~C, the core technical step in proving that $i:S\rightarrow X_m$ is an embedding is to prove that $\coker(\beta^1_M)$ is slope-stable in Series~A and~B and $\coker(\beta^2_M)$ is slope-stable in Series~C. This is the only input for the final proof in Series~A--C, and the reader can skip the following technical lemmas and directly read Proposition~\ref{f:recovery}, Proposition~\ref{f:D-no-length-two}, and Theorem~\ref{f:embedding} if desired.

\vspace{1.5em}

To prove slope-stability in Series~A, B and~C, it is convenient to obtain alternative presentations of the cokernels $\coker(\beta^1_M),\coker(\beta^2_M)$ as follows. 
In Series~A and~B the bundle $F$ is spherical (with $E$ being spherical in Series~A and isotropic in Series~B), whereas in Series~C the bundle $E$ is spherical (with $F$ being isotropic). To unify the proofs for Series~A, B and~C, we introduce the spherical bundle $G_0$, the bundle $K_0$, and the following short exact sequences on $S$:
\begin{align}
 \text{Series A and B:}\quad & (K_0,G_0) := (E,F), & 0 &\longrightarrow E \longrightarrow W\otimes F \longrightarrow N_0 \longrightarrow 0;\label{f:reflection-A}\\
 \text{Series C:}\quad & (K_0,G_0) := (F^*,E^*), & 0 &\longrightarrow F^* \longrightarrow W\otimes E^* \longrightarrow N_0 \longrightarrow 0.\label{f:reflection-B}
\end{align}
By Proposition~\ref{f:stability}, both morphisms $E\to W\otimes F$ and $F^*\to W\otimes E^*$ are injective on every fiber.
Thus the cokernels $N_0$ in both \eqref{f:reflection-A} and \eqref{f:reflection-B} are locally free sheaves on $S$.

\begin{lemma}\label{f:reflection}
 In Series~\textup{A}, \textup{B} and~\textup{C}, the bundle $N_0$ is a slope-stable vector bundle on $S$ with numerical invariants
\begin{equation}\label{f:reflection-data}
\begin{array}{c|c|c|c|c}
 \text{Series}  & v(N_0) & \rk N_0 & c_1(N_0)/h & v(N_0)^2\\ \hline
 \mathrm A  & m v_F-v_E & 2m-3 & m-1 & -2\\
 \mathrm B  & m v_F-v_E & 2m-3 & m-1 & 0\\
 \mathrm C &  m v(E^*)-v(F^*) & 3m-2 & -(m-1) & 0,
\end{array}
\end{equation}
and its Mukai pairings and extension groups with $G_0$ are given by
\begin{equation}\label{f:reflection-hom}
\begin{gathered}
 \langle v(G_0),v(N_0)\rangle = -m, \qquad \Hom_S(G_0,N_0) \simeq W,\\
  \qquad \Hom_S(N_0,G_0) =  \Ext^1_S(G_0,N_0) = 0.
\end{gathered}
\end{equation}
\end{lemma}
\begin{proof}
Additivity of Mukai vectors implies \eqref{f:reflection-data}. Since $v(G_0)^2=-2$ and $\langle v(G_0),v(K_0)\rangle=-m$, we have
\begin{equation}
\begin{aligned}
     v(N_0)^2 = (mv(G_0)-v(K_0))^2 = -2m^2 + 2m^2 + v(K_0)^2 = v(K_0)^2,\\
     \langle v(G_0),v(N_0)\rangle
= m v(G_0)^2 - \langle v(G_0),v(K_0)\rangle = -2m + m = -m.
\end{aligned}
\end{equation}

To prove that $N_0$ is slope-stable, we only need to prove that the dual
subbundle $N_0^*\subset W^*\otimes G_0^*$ is slope-stable. Note
that $\mu(N_0^*)$ is adjacent to $\mu(G_0^*)$ in the sense that their rank--degree pairs satisfy:
\[
 2(m-1) - (2m-3)\cdot 1 = 1 \quad(\text{Series A and B}), \qquad (3m-2)\cdot 1 -
3(m-1) = 1 \quad(\text{Series C}).
\]
Observe that if we have $(r,a), (s,b)\in \bz_{>0}\times \bz$ satisfying $rb-sa=1$, i.e. the vectors $(r,a)$ and $(s,b)$ form a $\bz$-basis of $\bz^2$, then any integer pair $(n,d)\in\bz_{>0}\times\bz$ can be written uniquely as $(n,d)=\alpha(r,a)+\beta(s,b)$ with $\alpha,\beta\in \bz$. If moreover $(n,d)$ satisfies the strict inequalities $a/r < d/n < b/s$, then we have by calculation
 $\alpha  > 0 $ and $ \beta  > 0.$
Since $\alpha,\beta\in\bz_{\ge 1}$, we obtain $n = \alpha r + \beta s \ge r+s$. Thus no fraction with positive denominator strictly smaller than $r+s$ can lie strictly between $a/r$ and $b/s$.

Suppose that there exists a proper saturated subsheaf $M_0\subset N_0^*$ violating the stability of
$N_0^*$. Since $M_0\subset W^*\otimes G_0^*$ and $G_0^*$ is
slope-stable, we have $\mu(N_0^*)\le\mu(M_0)\le\mu(G_0^*)$. Because
$\gcd(\rk N_0^*, m-1)=1$ and $\rk M_0<\rk N_0^*$, equality at the lower
bound $\mu(N_0^*)$ is impossible, and the observation in the last paragraph
forces $\mu(M_0)=\mu(G_0^*)$. Being a saturated subsheaf of the polystable sheaf $W^*\otimes G_0^*$, $M_0$ must contain a direct summand isomorphic to
$G_0^*$, yielding a nonzero homomorphism $G_0^*\to N_0^*$. However,
applying $\Hom_S(G_0^*,-)$ to $0\to N_0^*\to W^*\otimes G_0^*\to
K_0^*\to 0$ gives the exact sequence
\[
 0 \longrightarrow \Hom_S(G_0^*,N_0^*) \longrightarrow
W^*\otimes\End_S(G_0^*) \xrightarrow{\ \sim\ } \Hom_S(G_0^*,K_0^*),
\]
where the second nonzero map is the canonical isomorphism
$W^*\otimes\bc\xrightarrow{\sim}\Hom_S(K_0,G_0)=W^*$. Thus
$\Hom_S(G_0^*,N_0^*)=0$, which leads to a contradiction. Hence $N_0^*$ and $N_0$ are
slope-stable.

Finally, applying $\Hom_S(G_0,-)$ to $0\to K_0\to W\otimes G_0\to N_0\to 0$ and using
Proposition~\ref{f:extvanish}, 
sphericality of the bundle $G_0$ and the isomorphism $\Ext^2_S(G_0,K_0)\xrightarrow{\sim} W\otimes\Ext^2_S(G_0,G_0)$ (Serre dual to $W^*\otimes\End_S(G_0)\xrightarrow{\sim}\Hom_S(K_0,G_0)$) gives $\Hom_S(G_0,N_0)\simeq W$ and $\Ext^1_S(G_0,N_0)=0$. Since $\mu(N_0)>\mu(G_0)$, slope-stability gives $\Hom_S(N_0,G_0)=0$.
\end{proof}


Using the bundles $N_0$, we can define
the following canonical bundle homomorphism $\beta_M$:
\begin{equation}\label{f:beta}
 \beta_M := \begin{cases}
 \displaystyle U\otimes F \longrightarrow V\otimes N_0, & \text{in Series A and B},\\[6pt]
 \displaystyle V^*\otimes E^* \longrightarrow U^*\otimes N_0, & \text{in Series C},
 \end{cases}
\end{equation}
which is obtained by quotienting out the factor $E\otimes V$ in the definition of $\beta^1_M$ or quotienting out the factor $U^*\otimes F^*$ in the definition of $\beta^2_M$. Consequently, the kernels of the fiber maps in $\beta_M$ again compute the spaces of homomorphisms between quiver representations $R_s$ and $M$. The map $\beta_M$ also shares the same cokernel with $\beta^1_M$ in the Series~A and~B situation and shares the same cokernel with $\beta^2_M$ in the Series~C situation. We introduce the following notation:
\begin{equation}\label{f:C-definition}
 C_M := \coker(\beta_M).
\end{equation}
Because of the previous discussion, the sheaf $C_M$ is torsion-free on $S$, and its numerical invariants are as follows:
\begin{equation}\label{f:C-invariants}
\begin{array}{c|c|c|c|c}
 \text{Series} & v(C_M) & \rk C_M & c_1(C_M)/h & v(C_M)^2\\ \hline
 \mathrm A & 3v(N_0)-2v(G_0) & 6m-13 & 3m-5    & 12m-26\\
 \mathrm B & 3v(N_0)-2v(G_0) & 6m-13 & 3m-5    & 12m-8\\
 \mathrm C & 2v(N_0)-3v(G_0) & 6m-13 & -(2m-5) & 12m-18.
\end{array}
\end{equation}

\begin{proposition}\label{f:stable-cokernel}
For $m\ge3$ in Series~A or $m\ge4$ in Series~B and~C, and for every stable quiver representation $[M]\in X_m$, the torsion-free sheaf $C_M$ is slope-stable on $S$.
\end{proposition}
\begin{proof}
Suppose on the contrary that $C_M$ is not slope-stable. Let $G$ be a slope-stable torsion-free quotient sheaf of $C_M$ (which can be obtained as a stable Jordan--H\"older factor of the last Harder--Narasimhan subquotient of $C_M$). Then $0<\rk G<\rk C_M=6m-13$ and $\mu(G)\le\mu(C_M)$. On the other hand, since $C_M$ is a quotient of $V\otimes N_0$ (in Series~A and~B) or $U^*\otimes N_0$ (in Series~C) and $N_0$ is slope-stable by Lemma~\ref{f:reflection}, we must have $\mu(G)\ge\mu(N_0)$. In the following, we analyze the possible rank--degree pairs of $G$ in the interval $\mu(N_0)\le\mu(G)\le\mu(C_M)$ in each series and show that every possibility contradicts the stability of $M$.

\medskip\noindent\emph{Case 1: Series A and B.} Here $n:=\rk N_0=2m-3\ge 3$, $c_1(N_0)=(m-1)h$, $G_0=F$ and the sheaf $G$ satisfies
\begin{equation}\label{f:A-slope-sector}
 \frac{m-1}{n} = \mu(N_0) \le \mu(G) \le \mu(C_M) = \frac{3(m-1)-2}{3n-4}, \qquad 0 < \rk G < 3n-4.
\end{equation}
Because the rank--degree vectors $(n,m-1)$ of $N_0$ and $(2,1)$ of $F$ satisfy $n\cdot 1 - 2(m-1) = (2m-3)-(2m-2) = -1$, they form a $\bz$-basis of $\bz^2$. Consequently, we can write $(\rk G, c_1(G)/h) = u(n,m-1) - v(2,1)$ with $u,v\in\bz$. The slope bounds in \eqref{f:A-slope-sector} translate into $0\le v\le 2u/3$. Since $\rk G = un - 2v \ge u(n-4/3)$ and $\rk G < 3n-4 = 3(n-4/3)$, we must have $u\in\{1,2\}$. Since $0\le v\le 2u/3$, the only integer solutions $(u,v)$ are:
\begin{itemize}
\item $(u,v)\in\{(1,0),(2,0)\}$, where $\mu(G)=\mu(N_0)$;
\item $(u,v)=(2,1)$, where $(\rk G,c_1(G)/h)=(2n-2,n)$.
\end{itemize}

If $\mu(G)=\mu(N_0)$, any nonzero component map $N_0\to G$ of the surjection
$V\otimes N_0\twoheadrightarrow C_M\twoheadrightarrow G$ is a nonzero map
between slope-stable torsion-free sheaves of the same slope and thus must be generically surjective (with $(u,v)=(1,0)$). Since $N_0$ is locally free (hence reflexive), any such nonzero map must be an
isomorphism $N_0\xrightarrow{\sim} G$. Because $\End_S(N_0)=\bc$, the
surjection $V\otimes N_0\twoheadrightarrow G\simeq N_0$ is given by
$v_0^*\otimes\id_{N_0}$ for some nonzero functional $0\ne v_0^*\in
V^*$. Since this map vanishes on $\im(\beta_M)$, we see that the image of the subspace $U\otimes \bc.v_0^*$ via the map $U\otimes V^*\rightarrow \Hom_S(F,N_0)$ is zero, which violates the
condition $a_M(W^*\otimes U)=V$ in \eqref{f:king} in view of the natural isomorphism $\Hom_S(F,N_0) \simeq W$ given in \eqref{f:reflection-hom}.

Now suppose $(\rk G,c_1(G)/h)=(2n-2,n)$. Since $n\ge3$, we have $\rk G=2n-2>n=\rk N_0$, so the three component maps $N_0\to G$ in the surjective map $V\otimes N_0\twoheadrightarrow G$ cannot all be proportional. Thus there exist two linearly independent homomorphisms $N_0\to G$, defining a map $\Psi\colon N_0^{\oplus2}\to G$. The slope of its image $I:=\im(\Psi)\subset G$ satisfies $\mu(N_0)\le\mu(I)\le\mu(G)$. Because $n\cdot n - (2n-2)(m-1)=1$, the slopes $\mu(N_0)=(m-1)/n$ and $\mu(G)=n/(2n-2)$ are adjacent. 

If $\rk I<\rk G=2n-2$, then $\mu(I)<\mu(G)$, and the slope bound forces $\mu(I)=\mu(N_0)$ (see the argument in Lemma~\ref{f:reflection}) and $\rk I=n$ (because $\gcd(n,m-1)=1$). Since $I$ is a quotient sheaf of the polystable sheaf $N_0^{\oplus2}$ with equal slope, $I$ is slope-stable and then must be isomorphic to $N_0$. Consequently, both component maps of $\Psi$ have to factor through $I\simeq N_0$ and hence be proportional, which leads to a contradiction. 

Thus $\Psi$ has full generic rank $2n-2$. Moreover, $c_1(I)=c_1(G)=nh$ because otherwise we would have $\mu(I)\le(n-1)/(2n-2)=1/2 < (m-1)/(2m-3)=\mu(N_0)$. Therefore $Z:=\coker(\Psi)$ has finite length $l:=\length(Z)\ge 0$. Moreover $K:=\ker(\Psi)$ is locally free of rank $2$ and determinant $h$, and it is slope-stable because every rank-one subsheaf of $N_0^{\oplus2}$ has slope smaller than $1$:
\begin{equation*}
    0\rightarrow K\rightarrow N_0^{\oplus2}\xrightarrow{\Psi} G\rightarrow Z\rightarrow 0.
\end{equation*}

Recall that by assumption, the rank--degree vector of $G$ must be twice the rank--degree vector of $N_0$ minus the rank--degree vector of $F$, so we can write the Mukai vectors of $G$ and $K$ as follows:
\[
 v(G) = 2v(N_0) - v_F + t\mathbf p, \qquad v(K) = 2v(N_0) - (v(G)-l\mathbf p) = v_F
+ (l-t)\mathbf p \qquad (t\in\bz).
\]
Applying \eqref{f:stable-square} to $K$ gives $-2\le v(K)^2 = -2 - 4(l-t)$, so $t\ge l\ge 0$. Applying \eqref{f:stable-square} to the slope-stable sheaf $G$ gives:
\begin{itemize}
\item In Series~A, where $v(N_0)^2=-2$,
\begin{equation}\label{f:A-quotient-bound}
 -2 \le v(G)^2 = 4m - 10 - 4(n-1)t \quad\Longrightarrow\quad 0 \le l \le t \le \frac{m-2}{2m-4} = \frac{1}{2},
\end{equation}
which immediately forces $l=t=0$ for all $m\ge3$.
\item In Series~B, where $v(N_0)^2=0$,
\begin{equation*}
 -2 \le v(G)^2 = 4m - 2 - 4(n-1)t
\quad\Longrightarrow\quad 0\le l\le t \le \frac{m}{2m-4} \le 1.
\end{equation*}
If $t=1$ in Series~B, which by the inequality above requires $m=4$, $n=5$, Lemma~\ref{f:adjacent} proves $\Ext^1_S(N_0,G)=0$ because $(v(N_0)+v(G))^2 = (3v(N_0)-v_F+\mathbf p)^2 = 6m-2-2(3n-2) = 22-26 = -4 < -2$.
Since $\mu(G)>\mu(N_0)$, $\Hom_S(G,N_0)=0$ and the Riemann--Roch formula gives $\dim\Hom_S(N_0,G)=\chi(N_0,G)=-\langle v(N_0),2v(N_0)-v_F+\mathbf p\rangle = n - m = 1$, which contradicts the existence of two linearly independent maps from $N_0$ to $G$.
\end{itemize}

Thus in both Series~A and Series~B we have $t=l=0$ and $v(K)=v_F$. The uniqueness of the spherical bundle
(Proposition~\ref{f:existence}) forces $K\simeq F$. We obtain the exact
sequence:
\begin{equation}\label{f:A-destabilizing-sequence}
 0 \longrightarrow F \longrightarrow N_0^{\oplus2} \longrightarrow G
\longrightarrow 0.
\end{equation}
Applying $\Hom_S(N_0,-)$ to \eqref{f:A-destabilizing-sequence} and using
\eqref{f:reflection-hom}, we get the equality $\Hom_S(N_0,G)\simeq\bc^2$. Consequently,
the quotient map $V\otimes N_0\twoheadrightarrow G$ factors through
$N_0^{\oplus2}\twoheadrightarrow G$ via $p_V\otimes\id_{N_0}$, where $p_V\colon V\twoheadrightarrow\bc^2$ is a surjective
linear map with one-dimensional kernel
$\ell_V:=\ker(p_V)\subset V$. Because the map $V\otimes N_0\twoheadrightarrow G$
annihilates $\im(\beta_M)$, the composition
$(p_V\otimes\id_{N_0})\circ\beta_M\colon U\otimes F\to N_0^{\oplus2}$ takes
values in the kernel $K\simeq F\subset N_0^{\oplus2}$. Since $\End_S(F)=\bc$, this
induced map $U\otimes F\to F$ is of the form $\lambda_U\otimes\id_F$ for a
linear functional $\lambda_U\in U^*$. Choosing a nonzero line
$\ell_U\subset\ker(\lambda_U)\subset U$, we find that $\beta_M(\ell_U\otimes
F)\subset\ell_V\otimes N_0$,
which gives rise to a destabilizing subrepresentation of dimension vector $(1,1)$ of the stable quiver representation $M$ (in view of the isomorphism $\Hom_S(F,N_0) \simeq W$ in \eqref{f:reflection-hom}).

\medskip\noindent\emph{Case 2: Series C.} Here $n:=\rk N_0=3m-2\ge 10$, $c_1(N_0)=-(m-1)h$ and $G_0=E^*$ has rank--degree pair $(3,-1)$. Since $3(-(m-1)) - n(-1) = 1$, the vectors $(n,-(m-1))$ and $(3,-1)$ form a $\bz$-basis of $\bz^2$. Writing $(\rk G,c_1(G)/h) = u(n,-(m-1)) - v(3,-1)$, the slope bounds $\mu(N_0)\le\mu(G)\le\mu(C_M)=\mu\bigl(2v(N_0)-3v(G_0)\bigr)$ translate into $0\le v\le 3u/2$. Consequently, we have $\rk G = un-3v \ge u(n-9/2)$ and $\rk G < \rk C_M = 2n-9 = 2(n-9/2)$, which forces $u=1$ and $v\in\{0,1\}$.

If $(u,v)=(1,0)$, then $\mu(G)=\mu(N_0)$ and we must have $G\simeq N_0$ as in Series~A and~B. Consequently
the quotient map $U^*\otimes N_0\twoheadrightarrow N_0$ is given by evaluation
at a nonzero vector $0\ne u_0\in U$, which defines a destabilizing subrepresentation of dimension vector $(1,0)$ and violates the stability of $M$.

If $(u,v)=(1,1)$, then $(\rk G,c_1(G)/h)=(n-3,-(m-2))$. Pick a nonzero component map $\psi\colon N_0\to G$ of the surjective map $U^*\otimes N_0\twoheadrightarrow G$. Because we have the equality $n(-(m-2)) - (n-3)(-(m-1)) = 1$, the slopes $\mu(N_0)=-(m-1)/n$ and $\mu(G)=-(m-2)/(n-3)$ are adjacent. Since $\rk G=n-3<n$ and $\gcd(n,-(m-1))=1$, the equality $\mu(\im(\psi))=\mu(N_0)$ cannot be achieved and we should instead have $\mu(\im(\psi))=\mu(G)$ by the adjacent-slope argument of Lemma~\ref{f:reflection}. The image $\im(\psi)$ must have full rank $n-3$ by the slope-stability of $G$ and determinant $-(m-2)h$. Thus $Z:=\coker(\psi)$ has finite length $l\ge 0$, and $K:=\ker(\psi)$ is locally free of rank $3$ and determinant $-h$. Moreover, $K\subset N_0$ is slope-stable because no fraction with denominator $1$ or $2$ lies in the interval $[-1/3,-(m-1)/(3m-2)]$. Writing $v(G)=v(N_0)-v(G_0)+t\mathbf p$ and $v(K)=v(G_0)+(l-t)\mathbf p$, the bound \eqref{f:stable-square} for $K$ and $G$ yields
\begin{equation}\label{f:B-t-bound}
 0 \le l \le t \qquad\text{and}\qquad -2 \le v(G)^2 = 2m - 2 - 2(n-3)t
\quad\Longrightarrow\quad t \le \frac{m}{3m-5} < 1.
\end{equation}
Hence $t=l=0$, $K\simeq G_0=E^*$ and we have a short exact sequence
\begin{equation}\label{f:B-destabilizing-sequence}
 0 \longrightarrow G_0 \longrightarrow N_0 \longrightarrow G \longrightarrow 0.
\end{equation}
Using \eqref{f:reflection-hom}, we obtain $\Hom_S(N_0,G)\simeq\bc$, and consequently the quotient map
$U^*\otimes N_0\twoheadrightarrow G$ factors through some map $N_0\twoheadrightarrow
G$ via evaluation at a nonzero vector $0\ne u_0\in U$. Thus the image of
$(u_0\otimes\id_{N_0})\circ\beta_M\colon V^*\otimes G_0\to N_0$ lies in the kernel
$G_0\subset N_0$ appearing in the short exact sequence above. Since $\End_S(G_0)=\bc$, this map $V^*\otimes G_0\to G_0$
is given by a linear functional on $V^*$. Arguing similarly as before, this gives rise to a subrepresentation of $M$ of dimension vector $(1,1)$ and contradicts the stability of $M$.
\end{proof}

\begin{remark}
    Based on the Proposition above, the assignment of the slope-stable sheaf $C_M$ on $S$ to each $[M]\in X_m$ should give rise to a closed embedding of $X_m$ into a moduli space of stable sheaves on $S$, whose dimension is $12m-24$ in Series~A, $12m-6$ in Series~B, and $12m-16$ in Series~C.
\end{remark}

\begin{proposition}\label{f:recovery}
Let $m\ge3$ in Series~\textup{A} and $m\ge4$ in Series~\textup{B} and~\textup{C}, and let $s\in S$ be a closed point. The maximal minors of the bundle morphism
$\beta_{R_s}$ define the reduced closed point $\{s\}\subset S$
scheme-theoretically.
\end{proposition}
\begin{proof}
Let $[M]$ be $[R_s]$ and $C_s:=C_{R_s}$, which is the cokernel sheaf over $S$ defined before. We use the notation $r:=\rk C_s=6m-13$, and $\ell:=\length(C_s^{**}/C_s)$. By Proposition~\ref{f:stable-cokernel}, $C_s$ is slope-stable, and hence its reflexive hull $C_s^{**}$ is also slope-stable. By \eqref{f:defect-square} and \eqref{f:C-invariants}, if $\ell\ge 2$, then
\begin{equation}\label{f:defect-exclusion}
 v(C_s^{**})^2 = v(C_s)^2 - 2r\ell \le v(C_s)^2 - 4(6m-13) = \begin{cases}
 26 - 12m, & \text{in Series A},\\
 44 - 12m, & \text{in Series B},\\
 34 - 12m, & \text{in Series C}.
 \end{cases}
\end{equation}
For $m\ge3$ in Series~A, and for $m\ge4$ in Series~B and~C the above calculation contradicts the inequality \eqref{f:stable-square}. Therefore $\ell\le 1$. On the other hand, at the point $s$ itself, the identity morphism $\id_{R_s}$ of the quiver representation $R_s$ defines a nonzero element of $\ker\beta_{R_s}(s)$ (coming from $\ker\beta^1_{R_s}(s)$ or $\ker\beta^2_{R_s}(s)$), 
so $\beta_{R_s}$ is not a subbundle inclusion at $s$ and $C_s$ cannot be locally free at $s$. Consequently, $\ell=1$ and $\Supp(C_s^{**}/C_s)=\{s\}$.

It remains to determine the scheme structure of the degeneracy locus of $\beta_{R_s}$ at $s$, which by definition is cut out by the Fitting ideal $\mathrm{Fitt}_r(C_{s,s})$ of the finitely presented module $C_{s,s}:=C_s\otimes_{\sho_S}\sho_{S,s}$. Recall that the Fitting ideal does not depend on the choice of the presentation, and we will choose another local presentation to calculate it. Let $(\sho_{S,s},\mathfrak m_s)$ be the two-dimensional regular local ring of $S$ at $s$. Since $C_s^{**}$ is locally free of rank $r$ and $\length_{\sho_{S,s}}(C_{s,s}^{**}/C_{s,s})=1$, we have an exact sequence of $\sho_{S,s}$-modules
\[
 0 \longrightarrow C_{s,s} \longrightarrow \sho_{S,s}^{\oplus r}
\longrightarrow \sho_{S,s}/\mathfrak m_s \longrightarrow 0.
\]
Such $C_{s,s}$ must be in the following form:
\[
 C_{s,s} \simeq \mathfrak m_s \oplus \sho_{S,s}^{\oplus(r-1)}.
\]
If $(z_1,z_2)$ is a regular system of parameters generating $\mathfrak m_s$,
the direct sum of $\sho_{S,s}^{\oplus(r-1)}$ with the Koszul resolution
\[
 0 \longrightarrow \sho_{S,s} \xrightarrow{(-z_2,z_1)} \sho_{S,s}^{\oplus 2}
\xrightarrow{(z_1,z_2)} \mathfrak m_s \longrightarrow 0
\]
gives a presentation of $C_{s,s}$ with $r+1$ generators and one relation
$(-z_2,z_1,0,\dots,0)$. Using this presentation, the $r$-th Fitting ideal
$\Fitt_r(C_{s,s})\subset\sho_{S,s}$ is
generated by the $1\times 1$ minors of this relation matrix, leading to
$\Fitt_r(C_{s,s})=(z_1,z_2)=\mathfrak m_s$. Thus the maximal minors of $\beta_{R_s}$ cut out the reduced point
$\{s\}\subset S$ scheme-theoretically.
\end{proof}

The Proposition above also shows that the scheme-theoretical degeneracy loci of $\beta^1_{R_s}$ (in Series~A and~B) and $\beta_{R_s}^2$ (in Series~C) are equal to a single reduced point $s$ on $S$.

In Series~D, by contrast, Propositions~\ref{f:stable-cokernel} and~\ref{f:recovery} cannot be extended simply: for example, if we construct $N_0$ as in Series~A and~B, the Mukai vector $v(N_0)=mv_F-v_E$ would satisfy
\[
 v(N_0)^2 = 2m^2, \qquad \langle v_F,v(N_0)\rangle = m. 
\]
In this case, the vanishing in \eqref{f:reflection-hom} no longer holds, because $\dim\Ext^1_S(F,N_0) = 2m$. Moreover the cokernel sheaf would have $v(C_M)^2=6m(3m-2)$, so the double-dual argument in Proposition~\ref{f:recovery} would no longer force a length-one degeneracy locus. Instead, we deal with Series~D via the following Proposition.

\begin{proposition}\label{f:D-no-length-two}
In Series~\textup{D}, for $m\ge8$, no length-two subscheme of $S$ is mapped
scheme-theoretically to a reduced point by the finite classifying morphism $i\colon S\to X_m$.
\end{proposition}
\begin{proof}
Suppose on the contrary that a length-two subscheme $Z\subset S$ is contracted scheme-theoretically to a reduced point by $i$. Then the restriction of the family of quiver representations $F^*\otimes W^*\rightarrow E^*$ to $Z$ is a constant family. We consider the following elementary modification
\begin{equation}\label{f:D-elementary-modification}
 0 \longrightarrow J \longrightarrow F \longrightarrow \sho_Z \longrightarrow 0,
\end{equation}
where the map $F\rightarrow\sho_Z$ corresponds to a choice of a constant source line $\ell\subset H^0(Z,F^*|_Z)$.
Then $J$ is slope-stable with Mukai vector and pairings as follows:
\begin{equation}\label{f:D-j-invariants}
 v(J) = v_F - 2\mathbf p, \qquad v(J)^2 = 8, \qquad \langle v_E,v(J)\rangle = 6-m.
\end{equation}
Constancy of the quiver representation over $Z$ implies that the dimension of the image of the evaluation map
\[
 \ell\otimes W^* \longrightarrow \Hom_S(E,\sho_Z)
\]
is at most three, whereas its target has dimension six. On the other hand, this evaluation map can be obtained by  applying $\Hom_S(E,-)$ to \eqref{f:D-elementary-modification}. The associated long exact sequence and $\Ext^1_S(E,F)=0$ (by Proposition~\ref{f:extvanish}) show that 
\begin{equation}\label{f:D-initial-multiplicity}
 \nu_0 := \dim\Ext^1_S(E,J) \ge 3.
\end{equation}
When $m\ge8$, by Lemma~\ref{f:universal-extension} and Serre duality, the sheaf $G'$ fitting into the universal extension sequence $0\to E^{\oplus\nu_0}\to G'\to J\to 0$ is slope-stable, and \eqref{f:stable-square} gives
\[
 v(G')^2 = 8 - 2(m-6)\nu_0 \ge -2 \quad\Longrightarrow\quad (m-6)\nu_0 \le 5,
\]
contradicting \eqref{f:D-initial-multiplicity} for $m\ge8$.
\end{proof}

\begin{theorem}\label{f:embedding}
Let $(S,h)$ be a polarized K3 surface with $\Pic(S)=\bz. h$, and
let $E,F$ be any slope-stable vector bundles on $S$ with Mukai vectors $v(E),v(F)$
from any of Series~A--D of \eqref{f:families}, in the ranges
\begin{equation}\label{f:embedding-ranges-table}
\begin{array}{c|c}
 \text{Series} & \text{full-arrow embedding}\\ \hline
 \mathrm A & m\ge3\\
 \mathrm B,\mathrm C & m\ge4\\
 \mathrm D & m\ge8.
\end{array}
\end{equation}
Put $W^*=\Hom_S(E,F)$. Then for every point $s\in S$, the pointwise quiver
representation
\begin{equation}\label{f:classifying-map}
 R_s = \bigl[W^*\otimes F_s^* \rightarrow E_s^*\bigr]
\end{equation}
is stable. Fixing an isomorphism of $W^*$ with the arrow space of the $m$-Kronecker quiver, the resulting classifying morphism $i\colon S\to X_m$ is a closed embedding satisfying
\begin{equation}\label{f:restrictions}
 i^*\mathcal E \simeq E, \qquad i^*\mathcal F \simeq F, \qquad i^*L \simeq
\sho_S(h).
\end{equation}
\end{theorem}

\begin{proof}
By Proposition~\ref{f:stability} and the discussion following it, $i\colon
S\to X_m$ is a well-defined finite morphism satisfying \eqref{f:restrictions}. 

In Series~A, B and~C, for any stable quiver representation $[M]=[a_M\colon W^*\otimes U\to V]\in X_m$, 
which is interpreted as a constant family of quiver representations over $X_m$ by viewing $U$ and $V$ as trivial bundles $U\otimes \sho_{X_m}$ and $V\otimes \sho_{X_m}$, we also have the following bundle maps over $X_m$:
\begin{equation}
\begin{aligned}
 (\mathcal F\otimes U)\oplus(\mathcal E\otimes V)&\rightarrow W\otimes \mathcal F\otimes V,\\
      (U^*\otimes \mathcal F^*)\oplus(V^*\otimes \mathcal E^*)&\rightarrow W\otimes U^*\otimes \mathcal E^*,
\end{aligned}
\end{equation}
the kernels of whose fiber maps at a point $[M']\in X_m$ are equal to $\Hom_{kQ}( M',M)$ and $\Hom_{kQ}(M, M')$ respectively. Since both $M, M'$ are stable quiver representations, these fiber maps are injective exactly outside $[M]\in X_m$.
The pullbacks of the above maps via $i:S\rightarrow X_m$ are equal to $\beta^1_M,\beta^2_M$ respectively. Consequently the scheme-theoretical inverse images of the degeneracy loci of these bundle maps are equal to the degeneracy loci of $\beta^1_M$ and $\beta^2_M$ respectively. By Proposition~\ref{f:recovery}, this implies that the scheme-theoretical preimage of any $[M]\in X_m$ is empty if $[M]\notin i(S)$ and is equal to a single reduced point $s\in S$ with $[R_s]=[M]$ if $[M]\in i(S)$. Thus the morphism $i$ separates points and tangent vectors and must be a closed embedding.

In Series~D with $m\ge8$, Proposition~\ref{f:D-no-length-two} shows that no length-two subscheme of $S$ is mapped scheme-theoretically to a point by the finite morphism $i\colon S\to X_m$, which again implies that the map $i\colon S\hookrightarrow X_m$ is a closed embedding.
\end{proof}

\subsection{Restrictions to three-arrow subsystems}\label{d:projections-section}

Finally, we show that for $m\ge11$ in Series~A and~C, $m\ge15$ in Series~B and~D, and a general three-dimensional subspace $W_0^*\subset W^*$, the family of quiver representations $F^*\otimes W_0^*\rightarrow E^*$ induces an embedding of $S$ into the sixfold $X_3$. The proof that we adopt is an independent proof, which is short but only works for $m$ big enough.

 For any length-one or length-two subscheme $Z\subset S$, we consider the following restriction map:
\begin{equation}\label{restriction of arrows}
 W^* \longrightarrow H^0(Z, E^*\otimes F|_Z).
\end{equation}
The cokernel of this restriction map can be analyzed by
tensoring $0\to F\otimes
I_Z\to F\to F|_Z\to 0$ with $E^*$ and taking the associated long exact sequence. Recall that $\Ext^1_S(E,F)=0$. Using Serre
duality, we can identify the cokernel of the map $ W^* \longrightarrow H^0\bigl(Z,(E^*\otimes F)|_Z\bigr)$ with $\Ext^1_S(E,F\otimes I_Z)\cong \Ext^1_S(F\otimes I_Z,E)^*$.

Recall that $v(F)^2+v(E)^2$ is given by \eqref{f:numerical-pairing}, $\langle v(E),v(F)\rangle=-m$, and $\langle v(F),\mathbf p\rangle=-2, \ \langle v(E),\mathbf p\rangle=-3$ for the point class $\mathbf p=(0,0,1)$.
\begin{lemma}\label{d:evaluation-bounds}
In Series~\textup{A}--\textup{D}:
\begin{enumerate}[\textup{(}i\textup{)}]
\item For every point $s\in S$, the pointwise restriction map $W^*\to\Hom(E_s,F_s)$ is surjective whenever $m\ge10$ in Series~\textup{A}, $m\ge11$ in Series~\textup{B} and~\textup{C}, and $m\ge12$ in Series~\textup{D}.
\item For every length-two subscheme $Z$ of $S$, the cokernel of \eqref{restriction of arrows} is at most $3$-dimensional in Series~\textup{A} and~\textup{C} when $m\ge11$, and in Series~\textup{B} and~\textup{D} when $m\ge15$. Moreover, the cokernel is trivial in all four series when $m\ge22$.
\end{enumerate}
\end{lemma}
\begin{proof}
For $Z=\{s\}$, $v(F\otimes I_s)=v_F-2\mathbf p$, and by Lemma~\ref{f:adjacent} a nontrivial extension of $F\otimes I_s$ by $E$ would be slope-stable of square
\[
 (v_E+v_F-2\mathbf p)^2 = v_E^2 + v_F^2 - 2m + 20 < -2
\]
for $m\ge10$ in Series~A, $m\ge11$ in Series~B and~C, and $m\ge12$ in Series~D, proving $\Ext^1_S(F\otimes I_s,E)=0$.

For a subscheme $Z$ with $\length(Z)=2$, the sheaf $J_Z:=F\otimes I_Z$ has Mukai vector $v(J_Z)=v_F-4\mathbf
p$. If $\nu:=\dim\Ext^1_S(J_Z,E)>0$, Lemma~\ref{f:universal-extension} shows
that the universal extension of $J_Z$ by $E^{\oplus\nu}$ is slope-stable of
Mukai vector $v_F-4\mathbf p+\nu v_E$. Applying \eqref{f:stable-square} yields
\begin{equation}\label{d:jet-defect}
\begin{array}{c|c}
 \text{Series} & (v_F-4\mathbf p+\nu v_E)^2 \ge -2 \\ \hline
 \mathrm A & -2\nu^2 - 2m\nu+14+24\nu \ge -2 \iff \nu(\nu+m-12) \le 8,\\
 \mathrm B & -2 - 2m\nu+16+24\nu \ge -2 \iff \nu(m-12) \le 8,\\
 \mathrm C & -2\nu^2 - 2m\nu+16+24\nu \ge -2 \iff \nu(\nu+m-12) \le 9,\\
 \mathrm D & -2m\nu+16+24\nu \ge -2 \iff \nu(m-12) \le 9.
\end{array}
\end{equation}
In Series~A and~C with $m\ge11$, the above inequalities force $\nu\le 3$; in Series~B with $m\ge15$, $m-12\ge 3$ forces $\nu\le\lfloor 8/3\rfloor=2$; and in Series~D with $m\ge15$, $(m-12)\nu\le 9$ forces $\nu\le 3$. The last statement follows by the same reasoning.
\end{proof}
In the following, for a length-one or length-two subscheme $Z\subset S$, we introduce the notation $\Hom_Z$ to denote the image of the restriction map \eqref{restriction of arrows}:
\begin{equation*}
 \Hom_Z := \im\Bigl[
 W^* \longrightarrow H^0(Z, E^*\otimes F|_Z)
 \Bigr].
\end{equation*}
Because the image $\Hom_Z\subset\Hom(U,V)\oplus\Hom(U,V)$ for a length-two subscheme $Z\subset S$ can have codimension up to $3$ when $11\le m\le 21$, we need a linear-algebraic bound of codimension for the locus of elements in $\Hom_Z^{\oplus3}\subset\Hom(U,V)^{\oplus3}\oplus\Hom(U,V)^{\oplus3}$ such that the factors in the first direct summand and the second direct summand are related by the structure group $\textbf{G}=(\GL(U)\times\GL(V))/\GG_m$ or its Lie algebra $\mathfrak g=\Lie(\textbf{G})$ ($\dim \textbf{G}=12$).

\begin{lemma}\label{d:linear-incidence}
Let $M_{3,2}=\Hom(U,V)$ ($\dim U=2,\dim V=3,\dim M_{3,2}=6$), and let $H_0\subset M_{3,2}\oplus M_{3,2}$ be a vector subspace of codimension $c\le 3$ whose projection $H_0\to M_{3,2}$ to the first summand is surjective. Then inside $H_0^{\oplus3}$, both the locus of  $\bigl((u_i)_{i=1}^3,(v_i)_{i=1}^3\bigr)\in \Hom(U,V)^{\oplus3}\oplus\Hom(U,V)^{\oplus3}$ satisfying $v_i=g(u_i)$ ($\forall i=1,2,3$) for some $g\in \textbf{G}$, and the locus of triples satisfying $v_i=\xi(u_i)$ ($\forall i=1,2,3$) for some $\xi\in\Lie(\textbf{G})$, have Zariski closure of codimension at least $5$.
\end{lemma}
\begin{proof}
Since the first projection $H_0\to M_{3,2}$ is surjective, $H_0^\perp\subset M_{3,2}^*\oplus M_{3,2}^*$ projects injectively onto the second factor. Consequently, there exists a $c$-dimensional subspace $K\subset M_{3,2}^*$ ($c\le 3$) and a linear map $\alpha\colon K\to M_{3,2}^*$, such that the space of defining equations of $H_0$ inside $ M_{3,2}\oplus M_{3,2}$ is equal to $K$ via the following parameterization:
\begin{equation}\label{d:H-relations}
\lambda\in K \longrightarrow \bigl\{ \text{equation: } \alpha(\lambda)(u) + \lambda(v)
= 0  \text{ for }(u,v)\in M_{3,2}\oplus M_{3,2} \bigr\}.
\end{equation}
For a fixed linear operator $T\in \textbf{G}$ on $M_{3,2}$, we would like to consider the intersection of $H_0$ with the graph $\mathrm{Graph}(T)\subset M_{3,2}\oplus M_{3,2}$, which can be obtained from cutting $\mathrm{Graph}(T)$ by the equations above.
The subspace of equations which restricts to zero on $\mathrm{Graph}(T)$ is given as follows:
$$J_T:=\{\lambda\in K : \alpha(\lambda)+\lambda\circ T=0\}.$$ Using the notation $j:=\dim J_T\in\{0,1,2,3\}$, the space $H_0\cap\mathrm{Graph}(T)$ has dimension $6-(c-j)$, and has codimension $6-j$ in $H_0$ (and the codimension of $\bigl(H_0\cap\mathrm{Graph}(T)\bigr)^{\oplus3}$ inside $H_0^{\oplus 3}$ is equal to $3(6-j)$). 

When the linear operator $T$ varies in the group $\textbf{G}$, we first stratify the group $\textbf{G}$ according to the dimension $j$ of the associated subspace $J_T\subset K$. We will need to estimate the dimension of each stratum, and this will be done by analyzing the dimensions of fibers of the maps 
$$T\in \textbf{G}\longrightarrow [J_T]\in \mathrm{Gr}(j,K).$$
We notice that, for a fixed $j$-plane $J\subset K$ with ordered basis $(\lambda_1,\dots,\lambda_j)$, prescribing $\lambda_i\circ T = -\alpha(\lambda_i)$ ($1\le i\le j$) (i.e. $J\subset J_T$) restricts $T\in \textbf{G}$ to a coset of the stabilizer subgroup of $(\lambda_1,\dots,\lambda_j)$, leaving at most $12-d(J)$ parameters for such $T$, where $d(J)$ denotes the dimension of the $\textbf{G}$-orbit of $(\lambda_1,\dots,\lambda_j)\in(M_{3,2}^*)^j$. Over each stratum of $\textbf{G}$, we can analyze the codimension of the union of the bad loci $\bigl(H_0\cap\mathrm{Graph}(T)\bigr)^{\oplus3}$ as follows:
\begin{enumerate}[\textup{(}1\textup{)}]
\item \emph{$j=0$}: $\codim \ge 3(6-0) - 12 = 6$, where $12$ is the trivial upper bound for the dimension of the stratum corresponding to $j=0$.
\item \emph{$j=1$}: The $\textbf{G}$-orbit of any nonzero $3\times 2$ matrix is at least 4-dimensional (because the dimension of the orbit of rank-one matrices is $4$), and $[J]\in\bp(K)$ varies in dimension $c-1\le 2$, giving $\codim \ge 15 - (12-4) - 2 = 5$.
\item \emph{$j=2$}: If $J$ contains a rank-two matrix (labeled case $\alpha$), we can normalize this rank-two matrix to the canonical form. By a tedious discussion according to whether the images of other matrices in $J$ are contained in the image of this rank-two matrix, we can show that the stabilizer subgroup in $\textbf{G}$ has dimension $\le 4$ (so $d(J)\ge 8$). If every matrix in $J$ has rank $\le 1$, then either all matrices in $J$ share a common kernel line in $\bc^2$ (labeled case $\beta$, $d(J)=7$) or all matrices share a common image line in $\bc^3$ (labeled case $\gamma$, $d(J)=6$).

In the cases $\alpha$ and $\beta$, the choice of $J\in\mathrm{Gr}(2,K)$ is at most $2$-dimensional, giving $\codim\ge 12-(12-7)-2 = 5$. In the case $\gamma$, the choice of $J\in\mathrm{Gr}(2,K)$ is actually limited: any distinct 2-dimensional subspaces of the form $(\bc^2)^*\otimes v$ have pairwise trivial intersection, so at most one such 2-dimensional subspace $J$ can lie in the (at most) $3$-dimensional space $K$, giving $\codim\ge 12-(12-6)-0=6$.
\item \emph{$j=3$}: Here $c=3$ and $J=K$ is fixed. In the cases either $J$ contains a rank-two matrix (again $d(J)\ge 8$) or consists entirely of rank-one matrices sharing the same kernel ($d(J)=10$), we have $12-d(J)\le 4$, giving $\codim\ge 9-4=5$.
\end{enumerate}
On each of the four strata above, the total codimension in $H_0^{\oplus3}$ is at least $5$. The above proof was formulated for the action of $T\in \textbf{G}$, but it also works verbatim for $T\in\mathfrak g$.
\end{proof}

\begin{theorem}\label{d:projection}
Let $(S,E,F)$ be any Mukai pair from \eqref{f:families} on a K3 surface $(S,h)$ with $\Pic(S)=\bz. h$, where $m\ge11$ in Series~\textup{A} and~\textup{C}, $m\ge15$ in Series~\textup{B} and Series~\textup{D}. Then for a general three-dimensional subspace $W_0^*\in\Gr(3,W^*)$, the bundle morphism $F^*\otimes W_0^*\rightarrow E^*$ induces a closed embedding $i_{W_0^*}\colon S\hookrightarrow X_3$.
\end{theorem}
\begin{proof}
For each $s\in S$, Lemma~\ref{d:evaluation-bounds}(i) shows that $(W^*)^3\to\Hom(E_s,F_s)^{\oplus3}$ is surjective. Since the codimension of the unstable locus in the representation space $\Hom(E_s,F_s)^{\oplus3}\simeq \mathbf R$ is at least $3$, the preimage of this unstable locus is also of codimension at least 3. Because the point $s\in S$ varies only in a 2-dimensional family, we conclude that for a general 3-dimensional subspace $W_0^*\subset W^*$, the corresponding bundle morphism $F^*\otimes W_0^*\rightarrow E^*$ is a family of (pointwise) stable representations for the 3-Kronecker quiver of dimension vector $(2,3)$. This induces a morphism from $S$ to $X_3$.

For any length-two subscheme $Z\subset S$, the subspace 
$$\Hom_Z\subset H^0(Z, E^*\otimes F|_Z)\cong\Hom(U,V)\oplus\Hom(U,V)$$ 
satisfies the assumption of Lemma \ref{d:linear-incidence} by Lemma \ref{d:evaluation-bounds}. By Lemma \ref{d:linear-incidence}, the codimension of the locus in $(W^*)^3$ where the corresponding $(u_i)_{i=1}^3$ and $(v_i)_{i=1}^3$ give rise to isomorphic quiver representations (when $Z$ consists of two distinct points) or give rise to a tangent vector to the fiber of the principal $\textbf{G}$-bundle map 
$$\bigl(\Hom(U,V)^{\oplus3}\bigr)^{\mathrm{s}}\rightarrow X_3$$ (when $Z$ is a fat point of $S$) is at least $5$. Because length-two subschemes $Z$ can only vary in a four-dimensional family, we conclude that, for a general choice of a 3-dimensional subspace $W_0^*\subset W^*$, the corresponding map $i_{W_0^*}:S\rightarrow X_3$ separates points and tangent directions, and must be a closed embedding.
\end{proof}

Recall that the Fano sixfold $X_3$ is birational to the Hilbert scheme $\mathrm{Hilb}^3(\bp^2)$ parameterizing length-3 subschemes of $\bp^2$. More precisely, a birational morphism from $\mathrm{Hilb}^3(\bp^2)$ to $X_3$ can be directly constructed as in \cite[(3.5) and Remark 6.10]{LQZ01}, whose exceptional divisor is equal to the subvariety consisting of collinear length-3 subschemes of $\bp^2$ and the image of this exceptional divisor in $X_3$ is isomorphic to the dual projective space $(\bp^{2})^{*}$. By modifying the proof of the previous theorem slightly, we can show that the K3 surfaces from \eqref{f:families} with Picard number one can be embedded inside $\mathrm{Hilb}^3(\bp^2)$ when $m$ is big. Note that the birational morphism from $\mathrm{Hilb}^3(\bp^2)$ to $X_3$ is $\mathrm{PGL}(3,\bc)$($=\mathrm{PGL}(W_0^*)$)-equivariant, so that the choice of the identification of $W_0^*$ with the arrow space of the 3-Kronecker quiver will not affect the following argument. 
\begin{corollary}\label{X_3_Hilbert}
Let $(S,E,F)$ be any Mukai pair from \eqref{f:families} on a K3 surface $(S,h)$ with $\Pic(S)=\bz. h$, in the cases where $m\ge11$ in Series~\textup{A} and~\textup{C}, or $m\ge15$ in Series~\textup{B} and Series~\textup{D}. Then for a general three-dimensional subspace $W_0^*\in\Gr(3,W^*)$, the family of quiver representations $F^*\otimes W_0^*\rightarrow E^*$ induces a closed embedding of
   $S$ into $ \mathrm{Hilb}^3(\bp(W_0^*))$.
\end{corollary}
\begin{proof}
    We only need to pick a general $W_0^*$ such that the induced embedded image of $S$ inside $X_3$ is disjoint from the exceptional locus of the birational map $X_3\dashrightarrow \mathrm{Hilb}^3(\bp(W_0^*))$. As mentioned above, the involved exceptional locus is isomorphic to $\bp(W_0)$ and is of codimension $4$ inside $X_3$. Since the quotient map from the stable locus of the representation space to the GIT quotient space $X_3$ is a principal bundle morphism, we see that the codimension of the preimage of that $\bp(W_0)$ in $\mathbf R^{\mathrm s}$ is equal to $4$. For a fixed point $s\in S$, the map $(W^*)^{\oplus3}\to\Hom(E_s,F_s)^{\oplus3}$ is surjective and thus the locus of elements in $W^{*\oplus3}$ such that the image of the fiberwise representation $R_s$ lies in $\bp(W_0)\subset X_3$ is of codimension 4. Since $s\in S$ varies only in a 2-dimensional family, we are able to pick a general $W_0^*$ that has the desired property.
\end{proof}
For completeness of the exposition, we briefly recall the construction of the inverse rational map $X_3\dashrightarrow \mathrm{Hilb}^3(\bp(W_0^*))$ as follows. There exists a closed embedding of $X_3$ into $\Gr(3,S^2W_0)$ such that the pullback of the universal subbundle on $\Gr(3,S^2W_0)$ to $X_3$ is isomorphic to $\E^*$ (see \cite{Men24}). In the construction of such an embedding, we associate to each $[M]\in X_3$ a three-dimensional subspace $H_M\subset S^2W_0$. We can view $S^2W_0$ as the space of quadratic forms on $\bp(W_0^*)$. When $[M]$ is general, the common zero locus of the quadrics in $H_M$ is a length-3 subscheme of $\bp(W_0^*)$, which defines the desired rational map from $X_3$ to $\mathrm{Hilb}^3(\bp(W_0^*))$.

Such a closed embedding of $S$ can also be explained in a more conceptual way as follows. We consider the composition of the bundle maps $$F^*\boxtimes \sho_{\bp(W_0^*)}(-1)\hookrightarrow F^*\boxtimes W_0^*\subset (F^*\otimes W^*)\boxtimes \sho_{\bp(W_0^*)}\longrightarrow E^*\boxtimes \sho_{\bp(W_0^*)}$$
over $S\times \bp(W_0^*)$. The degeneracy locus of this composition map inside $S\times \bp(W_0^*)$ can be viewed as a flat family of length-3 subschemes of $\bp(W_0^*)$ parameterized by $S$ when $W_0^*\in \Gr(3,W^*)$ is general, in which case we obtain an induced closed embedding of $S$ into $\mathrm{Hilb}^3(\bp(W_0^*))$ according to the Corollary above.

\section{Projective models of genus 15 K3 surfaces}
\label{g15c:section}\label{sec:ambient}\label{subsec:setup}
We have shown that a polarized K3 surface $(S,h)$ of genus $g_{\mathrm C}=6m-3$ ($m\ge4$) with $\Pic(S)=\bz.h$ can be embedded into the moduli space $X_m$ of stable representations of the $m$-Kronecker quiver with dimension vector $(2,3)$, which is induced by the family of quiver representations $F^*\otimes \Hom(F^*,E^*)\rightarrow E^*$, where $(E,F)$ is an arbitrary pair of bundles satisfying the corresponding row of \eqref{r:series}. In fact, the same thing holds also in the $m=3$ case for general genus $15$ K3 surfaces, but the pair $(E,F)$ may not be an arbitrary pair. In this section, we will construct projective models of general genus $15$ K3 surfaces inside $X_3$, which directly describe the images of the embedded K3 surfaces inside the quiver moduli space.

\subsection{Geometry and universal bundles of \texorpdfstring{$ X_3$}{X = N(3;2,3)}}\label{subsec:ambient-geom}
In this section, we will simply use the notation $X:=X_3$ to denote the moduli space of stable representations of the $3$-Kronecker quiver with dimension vector $(2,3)$.
According to the discussion in Subsection~\ref{f:quiver}, the variety $X$ is a Fano sixfold of dimension $6$, with $\Pic(X)=\bz.L$ and $-K_X=3L$.
There exist universal bundles $\E^*,\F^*$ with ranks $3,2$ respectively, together with a bundle map $\F^*\otimes W^*\rightarrow \E^*$, which satisfies some universal property when considered as a family of quiver representations. Moreover, $\det\E=\det\F=L$ is the ample generator of the Picard group.

The variety $X$ admits many interesting geometric descriptions, as summarized in \cite{MM24}. For example, there exist embeddings of $X$ into $\Gr(3, \Sym^2 W)$ and $\Gr(2, \mathbb{S}_{(2,1)} W)$, such that the bundles $\E^*$ and $\F^*$ are pullbacks of the tautological subbundles over these Grassmannians.
Consequently, the vector bundles $\E$ and $\F$ are globally generated on $X$. The cohomological information of $\E$ and $\F$ was also derived in the same paper as follows: 
\begin{equation}\label{eq:ambient-ef-coh}
\begin{aligned}
\RG(X, \E) &\simeq \Sym^2 W^*[0] \simeq \bc^6[0], & \RG(X, \F) &\simeq \mathbb{S}_{(2,1)}W^*[0] \simeq \bc^8[0], \\
\RHom_X(\E, \E) &\simeq \bc[0], & \RHom_X(\F, \F) &\simeq \bc[0], \\
\RHom_X(\E, \F) &\simeq W^*[0] \simeq \bc^3[0], & \RHom_X(\F, \E) &= 0.
\end{aligned}
\end{equation}
In addition, some Schur modules associated to $\E,\F$ constitute the following full strong exceptional collection in $D^b(X)$ (see \cite[Theorem~1.1]{MM24}):
\begin{equation}\label{f.e.c.}
D^b(X)=\left\langle
\begin{array}{lllll}
\sho_X,&\E,&\F,& \E^*(1),&\mathfrak{sl}(\F)(1),\\
\sho_X(1),&\E(1),&\F(1),&\E^*(2),&\\
\sho_X(2),&\E(2),&\F(2),&\E^*(3)&
\end{array}
\right\rangle,
\end{equation}
where $\mathfrak{sl}(\F)=\ker(\SEnd(\F)\xrightarrow{\operatorname{tr}}\sho_X)$ and $\E(1):=\E\otimes L$.

Both dual universal bundles $\E,\F$ were constructed by descending some linearized vector bundles in the GIT construction. Nevertheless, there exists another dual universal bundle $\G$ of rank $3$, which shares the same status as $\E$ and was constructed as the kernel of the map $\F^*\otimes W^* \otimes L \longrightarrow \E^*\otimes L$ (note that $\F^*\otimes L=\F^*\otimes \det(\F)\simeq \F$):
\begin{equation}\label{eq:reflection-seq}
    0\longrightarrow \G\longrightarrow \F\otimes W^*\longrightarrow\E^*(1)=\Lambda^2\E\longrightarrow0.
\end{equation}
In fact, the dual to the first nonzero map in the above sequence gives a map $\F^*\otimes W\rightarrow \G^*$, which is again a family of stable quiver representations of dimension vector $(2,3)$ and induces an automorphism $\rho:X\rightarrow X$ satisfying 
\begin{equation}\label{eq:reflection-pullback}
    \rho^*\E=\G,\qquad \rho^*\F=\F,
\end{equation}
whenever we fix a noncanonical isomorphism $W\cong W^*$ (see \cite[Proposition 6.2]{Men24}).

The defining sequence of $\G$ exhibits the bundle $\G$ as the left mutation of $\E^*(1)$ across $\F$ (up to a shift). Consequently, we have the following full exceptional collection in \cite[Corollary~6.3]{Men24}:
\begin{equation}\label{eq:aut-invariant-collection}
\left\langle
\begin{array}{lllll}
\sho_X,&\E,&\G,&\F,&\mathfrak{sl}(\F)(1),\\
\sho_X(1),&\E(1),&\G(1),&\F(1),&\\
\sho_X(2),&\E(2),&\G(2),&\F(2)&
\end{array}
\right\rangle.
\end{equation}

\begin{proposition}\label{prop:reflection}
The bundles $\G$ and $\Lambda^2\G$ are globally generated,
with $\RG(X,\G)=\bc^6[0]$, $\RG(X,\Lambda^2\G)=\bc^{18}[0]$ and
\[
 \RHom_X(\G,\G)=\bc[0],\qquad
 \RHom_X(\G,\F)=W[0],\qquad \RHom_X(\F,\G)=0 .
\]
Moreover, $(\F,\Lambda^2\G)$ is a strong exceptional pair with
$\RHom_X(\F,\Lambda^2\G)=W[0]$.
\end{proposition}
\begin{proof}
Since the bundle $\G$ is related to the original universal bundle $\E$ via an automorphism of $X$ as shown in \eqref{eq:reflection-pullback}, all statements about $\G$ translate back to the corresponding known statements about $\E$ (after exchanging $W$ and $W^*$, which was used to construct the automorphism $\rho$). Note that $\Lambda^2\E\simeq\E^*(1)$ (because $\det\E=L$); thus we have the isomorphism $\RHom(\F,\Lambda^2\E)=\RHom(\F^*,\E^*)\cong W^*[0]$. The statement that
$\RG(X,\Lambda^2\E)\simeq\bc^{18}[0]$ follows from the short exact sequence \eqref{eq:reflection-seq}. The claim about the strong exceptionality of the pair $(\F,\Lambda^2\E)$ comes from the full strong exceptional collection \eqref{f.e.c.}.
\end{proof}

We call the bundle morphism $\F^*\otimes W\rightarrow \G^*$ the reflected universal representation. Tensoring this reflected universal representation with $L$ yields a morphism $b: \F\otimes W\rightarrow \Lambda^2\G,$
which fits into a short exact sequence by the symmetry between $\G$ and $\E$:
\begin{align}
 0&\longrightarrow\E\longrightarrow\F\otimes W
   \xrightarrow{b}\Lambda^2\G=\G^*(1)\longrightarrow0.\label{eq:intro-reflection}
\end{align}

\label{subsec:pencil}To construct a vector bundle whose general global sections cut out genus-$15$ K3 surfaces inside $X$, we start by picking a plane $P\subset W$. Let $\iota_P$ be the element in $W\otimes P^*$ corresponding to the inclusion $P\hookrightarrow W$ and define
$Q_P=(W\otimes P^*)/\bc.\iota_P$. Let $$j_P:\F\to\Lambda^2\G\otimes P^*$$
denote the induced map from the morphism $b$ above.

\begin{lemma}\label{lem:pencil-injective}
For every $P$, the map $j_P$ is a subbundle inclusion. Its cokernel $\B_P$ is a
globally generated vector bundle of rank four and determinant $L^{\otimes3}$. The bundle $\B_P$ admits the following
two locally free resolutions
\begin{align}
 0&\longrightarrow\F\xrightarrow{j_P}\Lambda^2\G\otimes P^*
       \longrightarrow\B_P\longrightarrow0,\label{eq:res-original}\\
 0&\longrightarrow\E\otimes P^*\longrightarrow\F\otimes Q_P
       \longrightarrow\B_P\longrightarrow0.\label{eq:res-reflected}
\end{align}
Moreover $\RG(X,\B_P)=\bc^{28}[0]$.
\end{lemma}
\begin{proof}
Recall that the fiber map of the reflected universal representation $\F^*|_x\otimes W\to\G^*|_x$ at any point $x\in X$ is a stable representation of the $3$-Kronecker quiver. 
If a nonzero $f\in\F|_x$ belongs to $\ker j_{P,x}$ (viewed as an element of $\F^*|_x$ by picking a local trivialization of $\det(\F)|_x$), then the composition of the maps $\bc.f\otimes P\hookrightarrow \bc.f\otimes W\rightarrow \G^*|_x$ is zero, which gives rise to a destabilizing subrepresentation $\bc.f\otimes W\rightarrow \mathrm{Im}(\bc.f\otimes W)\subset \G^*|_x$ of dimension vector $(1,1)$ and leads to a contradiction. Consequently the map $j_P$ is fiberwise injective and the cokernel $\B_P$ is a vector bundle. The statements about the rank, determinant and global generation now follow from Proposition~\ref{prop:reflection} and \eqref{eq:res-original}. To obtain the resolution \eqref{eq:res-reflected}, we tensor
\eqref{eq:intro-reflection} by $P^*$, quotient the middle term by $\F\otimes\bc.\iota_P$ and quotient the last term by $j_P(\F)$.
Finally \eqref{eq:res-original}, Proposition~\ref{prop:reflection} and \eqref{eq:ambient-ef-coh} give $h^0(X,\B_P)=28$ and the vanishing of higher degree cohomology.
\end{proof}

\subsection{K3 surfaces and restricted universal bundles}

To obtain a general polarized K3 surface of genus 15 inside $X$, we consider the zero locus $Z(\sigma)$ of a general global section $\sigma\in H^0(X,\B_P)$. Global generation property of the bundle $\B_P$ together with the adjunction formula show that the zero locus $Z(\sigma)$ is a smooth surface $S$ (possibly disconnected) with trivial canonical bundle.
On such a surface $S$ we set
\begin{equation*}
 E=\E|_S,\quad F=\F|_S,\quad G=\G|_S,\quad \sho_S(h)=L|_S.
\end{equation*}
\begin{lemma}\label{lem:surface-invariants}
For any $[P]\in \mathrm{Gr}(2,W)$, the zero locus $Z(\sigma)$ of a general global section $\sigma\in H^0(X,\B_P)$ is a nonempty smooth surface $S$, with $K_S\cong \sho_S$ and numerical invariants as follows:
\begin{equation}\label{eq:surface-numbers}
 h^2=28,\quad \int_S c_2(F)=9,\quad
 \int_S c_2(E)=12,\quad \int_S c_2(G)=15.
\end{equation}
\end{lemma}
\begin{proof}
Global generation property of $\B_P$ and Bertini's theorem imply that the zero locus of a general global section is smooth of codimension four and its fundamental class in $\CH^4(X)$ is $c_4(\B_P)$. The adjunction formula gives $K_S=\sho_S$. Nonemptiness of the zero locus follows from the nonzero intersection numbers below. Following \cite{MM24}, we write the Chern classes of the dual universal bundles $\E$ and $\F$ on $X$ as
\[
c_1 := c_1(\E) = c_1(\F) = c_1(L), \qquad d_2 := c_2(\F), \qquad c_2 := c_2(\E), \qquad c_3 := c_3(\E)
\]
in the Chow ring $\CH^*(X)$.  From the reflection sequence \eqref{eq:reflection-seq}, we obtain the Chern classes of the bundle $\G$:
\begin{equation}\label{eq:G-chern}
c_1(\G) = c_1, \qquad c_2(\G) = 3d_2 - c_2, \qquad c_3(\G) = c_3.
\end{equation}
The Chern classes of the bundle $\B_P$ can be computed from \eqref{eq:res-reflected}:
\begin{equation}\label{eq:Bp-chern}
\begin{aligned}
c_1(\B_P) &= 3c_1, \\
c_2(\B_P) &= 3c_1^2 + 5d_2 - 2c_2, \\
c_3(\B_P) &= -4c_1 c_2 +14c_1d_2- 5c_3, \\
c_4(\B_P) &= -c_2^2+7d_2^2.
\end{aligned}
\end{equation}
All the intersection numbers in the statement of the Lemma come from the above formulas and the table of top-degree intersection numbers given in \cite[Proposition~3.8]{MM24}.
\end{proof}

When the zero locus $Z(\sigma)$ is a smooth surface $S$, the Koszul resolution of $\sho_S$ gives
\begin{equation}\label{eq:koszul-ss}
 E_1^{-p,q}=H^q(X,K_p(\T))\quad\Longrightarrow\quad
 H^{q-p}(S,\T|_S),\qquad 0\le p\le4,
\end{equation}
where
$K_p(\T)$ denotes $\T\otimes\Lambda^p\B_P^*$.
In order to calculate the cohomology groups on the left hand side, we will use the powerful Teleman quantization. To keep the exposition clean, we defer the details of the applications of Teleman quantization to Appendix~\ref{sec:strata}.

\begin{lemma}\label{lem:OS-K3}
The zero locus of a general global section of $\B_P$ is a K3 surface $S$, and $h$ is a
primitive ample divisor on $S$ of square $h^2=28$.
\end{lemma}
\begin{proof}
In the spectral sequence \eqref{eq:koszul-ss} for $\T=\sho_X$, the terms with $p=1,2,3$ vanish by Lemma~\ref{lem:strict-normal-koszul} in the appendix.
The terms with $p=0,4$ are the cohomology groups of $\sho_X$ and $K_X=K_4(\sho_X)$.
Since $X$ is a Fano sixfold, the only nonzero entries in the spectral sequence are $E_1^{0,0}=\bc$ and $E_1^{-4,6}=\bc$. Thus $h^0(S,\sho_S)=1$ and
$h^1(S,\sho_S)=0$: the surface $S$ is connected and is a K3 surface.
By Lemma~\ref{lem:surface-invariants}, we have $h^2=28$.
If $h=n h_0$ for some divisor $h_0$ with $n>1$, then $n^2\mid28$. Hence $n=2$
and $h_0^2=7$, which is impossible because the self-intersection number of any divisor $h_0$ should be an even number.
\end{proof}
In fact the conclusion that $S$ is a connected K3 surface holds whenever the zero locus $S=Z(\sigma)$ is a (a priori not necessarily connected) smooth surface because the only essential input in the proof above is the Koszul resolution. 
\begin{lemma}\label{lem:GF-sections}\label{lem:GF-hom-ext}
The spaces of global sections of $E,F$ on $S$ sit inside the following exact sequences:
\begin{align}
0&\longrightarrow H^0(X,\E)\longrightarrow H^0(S,E)
      \longrightarrow P\longrightarrow0,\label{eq:G-sec-seq}\\
0&\longrightarrow H^0(X,\F)\longrightarrow H^0(S,F)
      \longrightarrow \bc\longrightarrow0.\label{eq:F-sec-seq}
\end{align}
The higher cohomology groups of $E,F$ vanish. The bundles of homomorphisms satisfy
\begin{equation}\label{eq:GF-ext-dims}
 h^\bullet(S,\SEnd E)=(1,0,1),\quad
 h^\bullet(S,\SEnd F)=(1,2,1),\quad
 h^\bullet(S,E^*\otimes F)=(3,0,0).
\end{equation}
Moreover, the restriction map from $\Hom_X(\E,\F)=W^*$ to $\Hom_S(E,F)$ is an isomorphism.
\end{lemma}
\begin{proof}
All these assertions follow from the spectral
sequence \eqref{eq:koszul-ss}. For $\T=\E,\F$, the cohomology groups of $K_p(\T)$ vanish
for $p\ge2$, whereas \[
 \RG(X,K_1(\E))=P[-1],\qquad
 \RG(X,K_1(\F))=(\bc.\iota_P)^*[-1]
\] by Lemma~\ref{app:vertex-restriction-terms}.
Consequently the Koszul spectral sequence gives
\eqref{eq:G-sec-seq} and \eqref{eq:F-sec-seq}. 
For the three bundles of homomorphisms, the only nonzero entries of \eqref{eq:koszul-ss} are listed in
\eqref{eq:E1-table} of the appendix. Each differential map on each page $E_i \ (i\ge 1)$ of the spectral sequence is zero, which allows us to conclude.
\end{proof}

\subsection{Deformations and dominance result}
\label{subsec:hilbert-completeness}
To show that any general polarized K3 surface of genus 15 arises in the previous construction, we will allow the choices of $[P]\in \Gr(2,W)$ and $\sigma\in H^0(X,\B_P)$ to vary and show that we get a dominant family of genus 15 K3 surfaces therein.

Let $\mathcal P\subset W\otimes\sho_{\Gr(2,W)}$ be the
tautological subbundle on the Grassmannian $\Gr(2,W)$. Over $X\times \Gr(2,W)$, we have the following short exact sequence which globalizes the construction in \eqref{eq:res-original}:
\begin{equation}\label{eq:global-B-seq}
 0\longrightarrow\F\boxtimes\sho_{\Gr(2,W)}
 \longrightarrow\Lambda^2\G
     \boxtimes\mathcal P^*
 \longrightarrow\B\longrightarrow0 .
\end{equation}
The cohomology and base change theorem shows that the pushforward of $\B$ to the Grassmannian $\Gr(2,W)$ is a rank-$28$ bundle $\mathscr H$ with fiber $H^0(X,\B_P)$ over the point $[P]\in \Gr(2,W)$. Consequently, the projective spaces of nonzero global sections of $\B_P$ are parameterized by
$\mathscr P=\bp_{\Gr(2,W)}(\mathscr H)$, which is $29$-dimensional.
We write $\mathscr P^{\mathrm{sm}}$ for the open subset of $\mathscr P$ consisting of nonzero global sections $[\sigma]\in \bp(H^0(X,\B_P))$ whose zero loci are smooth surfaces inside $X$. 

We first identify the first-order deformation space of the vector bundle $\B_P$ on $X$ with the tangent space of $\Gr(2,W)$ at the point $[P]$.

\begin{lemma}\label{lem:ext-Bp}
The only nonzero extension groups from $\B_P$ to itself on $X$ are
\begin{equation}\label{eq:ext-Bp}
 \Hom(\B_P,\B_P)=\bc,\qquad
 \Ext^1(\B_P,\B_P)\simeq\Hom(P,W/P).
\end{equation}
Under this identification, the Kodaira--Spencer map of the family of
bundles on $X$ parameterized by $\Gr(2,W)$ is an isomorphism: $T_{[P]}\Gr(2,W)=\Hom(P,W/P)\simeq \Ext^1(\B_P,\B_P)$.
\end{lemma}
\begin{proof}
 By Proposition~\ref{prop:reflection}, we have $\RHom(\Lambda^2\G,\F)=0$
and $\RHom(\F,\Lambda^2\G)=W[0]$. Using the two-term resolution
$[\F\to \Lambda^2\G\otimes P^*]$ for $\B_P$, the complex of derived endomorphisms $\RHom(\B_P,\B_P)$ is quasi-isomorphic to the following complex placed in degrees zero and one:
\begin{equation}\label{eq:end-Bp-complex}
 \bc\oplus\End(P^*)\longrightarrow W\otimes P^*,\qquad
 (a,u)\longmapsto(\mathrm{Id}_W\otimes u)(\iota_P)-a\iota_P ,
\end{equation}
where $\iota_P$ is the tensor associated to the inclusion $P\hookrightarrow W$. 
An element $(a,u)$ lies in the kernel if and only if $u=a\mathrm{Id}_{P^*}$
and the image of the differential map above is $\Hom(P,P)\subset\Hom(P,W)$, which gives \eqref{eq:ext-Bp}. The last statement follows naturally from this identification.
\end{proof}
The following Proposition reveals the relation between the deformations of $S$ as subschemes of $X$ and the deformations of the parameters $(P,[\sigma])$ in the construction.
\begin{proposition}\label{prop:hilbert-etale}
When the zero locus $S=Z(\sigma)$ is a smooth surface,
for the normal bundle $N:=N_{S/X}=\B_P|_S$ one has
\begin{equation}\label{eq:normal-coh}
             h^\bullet(S,N)=(29,0,0).
\end{equation}
The morphism $\mathscr P^{\mathrm{sm}}\to\Hilb(X)$ is \'etale at
$(P,[\sigma])$, and the Hilbert scheme is smooth of dimension $29$ there.
\end{proposition}
\begin{proof}
Recall that $\RG(X,\B_P)=\bc^{28}[0]$ by Lemma~\ref{lem:pencil-injective}. In order to calculate $\RG(S,N)=\RG(X,\B_P|_S)$, we need to calculate $\RG(X, \B_P\otimes \mathcal I_S)$.
We tensor the Koszul resolution of $\mathcal I_S$ by $\B_P$.
Its terms $K_p(\B_P)$ for $p=2,3,4$ have vanishing cohomology by Lemma~\ref{lem:strict-normal-koszul}, which implies that 
$\RG(X,\SEnd(\B_P))\simeq\RG(X,\B_P\otimes\mathcal I_S)$.
Now \eqref{eq:ext-Bp} allows us to obtain
\begin{equation}\label{eq:normal-exact-seq}
 0\longrightarrow\bc.\sigma\longrightarrow H^0(X,\B_P)
 \longrightarrow H^0(S,N)\longrightarrow\Ext^1(\B_P,\B_P)
 \longrightarrow0
\end{equation}
and $H^{>0}(S,N)=0$. This proves \eqref{eq:normal-coh}, and the
vanishing of $H^1(S,N)$ gives the smoothness of the Hilbert scheme at the point $[S]$.

Note that the cokernel $H^0(X,\B_P)/\bc.\sigma$ of the first nonzero map in \eqref{eq:normal-exact-seq} is exactly the tangent space to the projective space fiber $\bp(H^0(X,\B_P))$. The restriction of the differential map of the morphism $\mathscr P^{\mathrm{sm}}\to\Hilb(X)$ is
exactly the injective map sending $H^0(X,\B_P)/\bc.\sigma$ into $H^0(S,N)$ in \eqref{eq:normal-exact-seq}. 
The claim that the morphism $\mathscr P^{\mathrm{sm}}\to\Hilb(X)$ is \'etale now follows from Lemma~\ref{lem:ext-Bp} which identifies $T_{[P]}\Gr(2,W)$ with $\Ext^1(\B_P,\B_P)$.
\end{proof}
 We have shown that any 2-dimensional smooth zero locus of a global section of $\B_P$ must be a K3 surface equipped with a primitive polarization $h$ of genus $15$. Consequently the universal family of zero loci inside $\mathscr P^{\mathrm{sm}}\times X$ is a family of polarized K3 surfaces of genus $15$ and induces a morphism from $\mathscr P^{\mathrm{sm}}$ to the coarse moduli space $\mathscr M_{15}$ of polarized K3 surfaces of genus $15$.

\begin{proposition}\label{prop:kodaira-spencer}
The Kodaira--Spencer map of the universal family over $\mathscr P^{\mathrm{sm}}$ at every
$(P,[\sigma])$ has rank $19$. Its image is the hyperplane
\[ \ker\bigl(H^1(S,T_S)\xrightarrow{\lrcorner\, h}H^2(S,\sho_S)\bigr)\subset H^1(S,T_S). \]
\end{proposition}
\begin{proof}
The restriction of the exact sequence \eqref{tangentbundle} gives a resolution of the restricted tangent bundle $T_X|_S$:
\begin{equation}\label{eq:restricted-euler}
 0\longrightarrow\sho_S\longrightarrow\SEnd(E)\oplus\SEnd(F)
 \longrightarrow\SHom(E,F)\otimes W\longrightarrow T_X|_S
 \longrightarrow0 .
\end{equation}
Let $Q_0$ be the cokernel of the first nonzero map in this exact sequence. The bundle $Q_0$ is actually isomorphic to the direct sum of the bundles of trace-zero endomorphisms of $E,F$ and one copy of the structure sheaf $\sho_S$. 
Lemma~\ref{lem:GF-hom-ext} shows that
$h^\bullet(S,Q_0)=(1,2,1)$, which allows us to conclude that $h^\bullet(S,T_X|_S)=(10,1,0)$. 
The long exact sequence associated to the short exact sequence $0 \to T_S \to T_X|_S \to N \to 0$ now shows that the rank of the map $H^0(S,N)\rightarrow H^1(S,T_S)$ is $19$. Proposition~\ref{prop:hilbert-etale} has identified $H^0(S,N)$ with the tangent space to $\mathscr P^{\mathrm{sm}}$; thus the rank of the Kodaira--Spencer map is also $19$. Since $h$ is an ample polarization on every element in the family parametrized by $\mathscr P^{\mathrm{sm}}$, the 19-dimensional image is the same as stated in the Proposition. 
\end{proof}

\begin{theorem}\label{thm:main}\label{g15c:main}
\begin{enumerate}[\textup{(}i\textup{)}]
\item The induced map from $\mathscr P^{\mathrm{sm}}$ to the coarse moduli space $\mathscr M_{15}$ of primitively polarized K3 surfaces of genus $15$ is dominant.
\item On a general zero locus $S=Z(\sigma)$, the bundles $E,F$ are slope-stable and globally
generated, with $v(E)=(3,h,5)$ and $v(F)=(2,h,7)$. The restricted universal quiver representation $F^*\otimes W^*\to E^*$ on $S$ induces an isomorphism $W^*\simeq \Hom(F^*,E^*)$. In particular $E$ is the unique stable bundle of Mukai vector $(3,h,5)$
when $\Pic(S)=\bz. h$.
\end{enumerate}
\end{theorem}

\begin{proof}
By Proposition~\ref{prop:kodaira-spencer} and the local Torelli Theorem \cite[Chapters~6--7]{Huy16}, the image of the polarized period map contains an open analytic subset
near the image of each point of $\mathscr P^{\mathrm{sm}}$. The classifying morphism from $\mathscr P^{\mathrm{sm}}$ to the irreducible space $\mathscr M_{15}$ is therefore dominant.
Both bundles $E$ and $F$ are globally generated because $\E,\F$ are globally generated, and they are simple by Lemma~\ref{lem:GF-hom-ext}.

A very general polarized K3 surface of genus $15$ has Picard group $\Pic(S)=\bz. h$. Hence \cite[Lemma 5.6]{Men26}
gives slope-stability of $E,F$ on such very general polarized K3 surfaces. Openness of slope-stability implies that the slope-stability holds
on a nonempty Zariski open subset of the parameter space $\mathscr P^{\mathrm{sm}}$. 

By \eqref{eq:surface-numbers}, $\int_S c_2(E)=12$,
$\int_S c_2(F)=9$ and $\int_S c_2(G)=15$.
All three bundles have determinant $\sho_S(h)=L|_S$. Substitution in
$v(D)=(\rk(D),c_1(D),\rk(D)+c_1(D)^2/2-c_2(D))$ gives
\begin{equation}\label{eq:mukai-vectors-S}
             v(E)=(3,h,5),\qquad v(F)=(2,h,7),\qquad
             v(G)=(3,h,2).
\end{equation}
In particular, $v(E)^2=-2$, $v(F)^2=0$ and $\langle v(E),v(F)\rangle=-3$. The isomorphism $W^*\simeq \Hom(F^*,E^*)$ follows directly from Lemma~\ref{lem:GF-hom-ext}, which shows that we are exactly back to the setting of Series~C for $m=3$.
\end{proof}
\begin{corollary}\label{one-fixed-P0}
For any fixed $P_0\in\Gr(2,W)$, the subfamily of K3 surfaces parametrized by an open subset of
$\bp (H^0(X,\B_{P_0}))\simeq\bp^{27}$ induces a dominant map to $\mathscr M_{15}$.
\end{corollary}
\begin{proof}
There exists an action of the group $\GL(W)$ on the quiver moduli space $X$ by descending the action of $\GL(W)$ on the representation space $\textbf R=U^*\otimes V\otimes W$. The same group also acts transitively on $\Gr(2,W)$ and transports
the bundle $\B_{P_0}$ equivariantly. Consequently, the image of the polarized K3 surfaces constructed using a single fixed bundle $\B_{P_0}$ is equal to the image obtained from the whole family parameterized by $\mathscr P^{\mathrm{sm}}$ in the coarse moduli space $\mathscr M_{15}$.
\end{proof}
This immediately yields the following corollary:
\begin{corollary}\label{cor:unirational}
The coarse moduli space $\mathscr{M}_{15}$ of primitively polarized K3 surfaces of genus $15$ is unirational.
\end{corollary}

Finally, we recall that for any K3 surface $S$, Beauville and Voisin \cite{BV04} introduced the canonical $0$-cycle class $c_S$ such that all intersections of divisors and $c_2(T_S)$ in $\operatorname{CH}^2(S)$ lie in the cyclic subgroup $\mathbb{Z}. c_S$ generated by $c_S$. We write $\mathscr{M}_g^\circ \subset \mathscr{M}_g$ for the open subvariety which parameterizes primitively polarized K3 surfaces of genus $g\ge3$ with trivial automorphism groups, and write $\mathcal{S}_g^\circ \to \mathscr{M}_g^\circ$ for the universal family of such K3 surfaces over $\mathscr{M}_g^\circ$. The generalized Franchetta conjecture proposed by O'Grady in \cite[Section 5]{Franchetta} predicts that the restriction of any codimension-two cycle class in $\operatorname{CH}^2(\mathcal{S}_g^\circ)$ to the fiber over $[S]\in \mathscr M_g^\circ$ is a multiple of $c_S$. 
\begin{corollary}\label{franchetta}
    O'Grady's generalized Franchetta conjecture holds for $g = 15$.
\end{corollary}
\begin{proof}
    By \cite[Theorem 1.2]{Lu}, it suffices to prove that the universal family $\mathcal{S}_g^\circ$ is rationally connected. In our setting for $g=15$, it suffices to prove that the universal family over an open subset of $\bp (H^0(X,\B_{P_0}))$ is rational (we fix a $[P_0]\in \Gr(2,W)$). The moduli space $X$ is rational by \cite[Theorem 6.4]{rational}. For points $x\in X$, the spaces of elements $\sigma\in \bp(H^0(X,\B_{P_0}))$ vanishing at $x$ form a projective bundle over $ X$ (because the bundle $\B_{P_0}$ is globally generated), and this projective bundle is birational to the universal family over an open subset of $\bp (H^0(X,\B_{P_0}))$, which allows us to conclude. 
\end{proof}

\section{Projective models in six further genera}\label{rem:lowgenus}
In this section, we continue to describe the images of the embedded K3 surfaces inside quiver moduli spaces $X_m$ in some cases, which leads to explicit projective models of general polarized K3 surfaces of certain genera similar to the genus 15 case in the last section. More precisely, we present several Kronecker quiver moduli spaces together with some vector bundles on them, whose general global sections cut out general K3 surfaces of certain genera. The relevant genera, quiver moduli spaces and vector bundles are listed in the following table.
\begin{table}[htbp]\centering\small
\begin{tabular}{@{}cccc l@{}}
\toprule
Series&Genus&Ambient space&Rank&Cutting Bundle\\
\midrule
A&6 &$X_3$&4 &$\E\oplus L^{\otimes 2}$\\
A&12&$X_4$&10&$\E^{\oplus3}\oplus L$\\
A&18&$X_5$&16&$\E\oplus\ker(W^*\otimes\E\to\F)$\\
B&10&$X_3$&4 &$\F\oplus L^{\oplus2}$\\
B&16&$X_4$&10&$\E^{\oplus2}\oplus\F^{\oplus2}$\\
C&21&$X_4$&10&$\ker(W^*\otimes\F\to\Lambda^2\E)^{\oplus2}$\\
\bottomrule
\end{tabular}
\caption{Proposals of projective models inside $X_m$}
\label{tab:lowgenus-bundles}
\end{table}

In the literature, for any genus $g$ listed above, the projective models of general polarized K3 surfaces of genus $g$ have already been constructed in \cite{Muk88,Muk92,Muk16,Men26} and \cite[Theorem~10]{Muk06}. The projective models of genus $16$ K3 surfaces in \cite{Muk16} are exactly the same as in the table. In the following, we will explain why the constructions listed in the above table give projective models for general polarized K3 surfaces of genera $g=6,10,12$ by linking them to the constructions in the literature. In future work, we will show that the proposed constructions here also give projective models of K3 surfaces of genera $18$ and $21$.
\subsection{Series A: \texorpdfstring{$g=6,12,18$.}{}}
\label{rem:series-a}
\paragraph{Genus six K3 surfaces inside $X_3$.}
The projective models of general genus $6$ K3 surfaces were constructed by Mukai in \cite{Muk88}. More precisely, a general genus $6$ K3 surface is the subvariety obtained from cutting $\Gr(3,5)$ by three general hyperplane sections and one general quadric section in the Pl\"ucker embedding.
In other words, such a general K3 surface can be obtained as a general anticanonical section of the \emph{unique} Fano threefold $V_5$ of index 2 and degree 5: such a Fano threefold can be described by a general codimension 3 linear section of $\Gr(3,5)$ (and any two general codimension 3 linear sections are isomorphic to each other).

Here we propose to take the zero locus of a general global section of 
\begin{equation}\label{rem:cut-six}
                  \E\oplus L^{\otimes2}
\end{equation}
inside $X_3$ to obtain a general K3 surface of genus $6$. In fact, the dual of the evaluation morphism $\mathcal E^* \hookrightarrow H^0(X_3,\mathcal E)^*\otimes \sho_{X_3}$ induces an embedding of $X_3$ into $\Gr(3,6)$ (see \cite{Men24}); thus the zero locus $V_5'$ of a general global section of $\E$ is equal to the transverse intersection of $X_3\subset \Gr(3,6)$ with a general $\Gr(3,5)\subset\Gr(3,6)$ inside $\Gr(3,6)$.
Furthermore, Faenzi's Lemma~2.3 in \cite{FaenziV5}
identifies such a general transverse intersection $V_5'$ with the quintic Fano threefold $V_5$.

By construction, we have $K_{V_5'}^*=L^{\otimes 2}|_{V_5'}$ and the following exact sequence on $X_3$ from the Koszul resolution:
$$0\rightarrow \det\E^*\otimes L^{\otimes 2}\rightarrow \Lambda^2\E^*\otimes L^{\otimes 2}\rightarrow\E^*\otimes L^{\otimes 2}\rightarrow L^{\otimes 2}\rightarrow K_{V_5'}^*\rightarrow0.$$
Teleman quantization easily shows that all higher cohomology groups of $\Lambda^i \E^*\otimes L^{\otimes 2}$ vanish. Consequently, the restriction map $H^0(X_3,L^{\otimes 2})\rightarrow H^0(V_5',K^*_{V_5'})$ is surjective. This finally allows us to conclude that general polarized K3 surfaces of genus 6 arise as the zero loci of general global sections of $\E\oplus L^{\otimes 2}$ over $X_3$ based on Mukai's result.
Routine calculation shows that 
$v(\E|_S)=(3,h,2)$ and $v(\F|_S)=(2,h,3)$, which recover Series~A for $m=3$.

\paragraph{Genus twelve K3 surfaces inside $X_4$.}
Mukai has constructed projective models for general K3 surfaces of genus $12$ in \cite[Theorem 10]{Muk06}. More precisely, with $\mathcal U_3$ denoting the universal subbundle on $\Gr(3,\bc^7)$,
a general K3 surface of genus $12$ can be obtained as the zero locus of a general global section of $(\Lambda^2\mathcal U_3^*)^{\oplus 3}\oplus \sho_{\Gr(3,7)}(1)$ inside $\Gr(3,7)$. In other words, such a general K3 surface can be obtained as a general anticanonical section of a general prime Fano threefold $V_{22}$ of index 1 and degree $22$: such a general Fano threefold can be described by the zero locus of a general global section of $(\Lambda^2\mathcal U_3^*)^{\oplus 3}$. In fact, there exist several different descriptions of general prime Fano threefolds $V_{22}$ of degree $22$ in \cite{Muk922,Muk89}, and the relation between these different descriptions was explained in \cite{SchreyerV22}.

One of the descriptions of such general $V_{22}$ was related to the quiver moduli space $X_4$ as follows. The dual of the evaluation morphism $\mathcal E^*\hookrightarrow H^0(X_4,\mathcal E)^*\otimes \sho_{X_4}$ induces an embedding of $X_4$ into $\Gr(3,10)$, which is compatible with a birational morphism from one of the irreducible components of the Hilbert scheme of twisted cubics in $\bp^3$ (see \cite{EPS87}). The paper \cite{SchreyerV22} explained that a general $V_{22}$ can be obtained as the zero locus of a general global section of $\E^{\oplus3}$ inside $X_4$, which is equivalent to the intersection of $X_4\subset \Gr(3,\bc^{10})$ with a general $\Gr(3,\bc^7)\subset \Gr(3,\bc^{10})$ inside $\Gr(3,\bc^{10})$.

Here we propose to construct a general genus $12$ K3 surface as the zero locus of a general global section of
\begin{equation}\label{rem:cut-twelve}
                     \E^{\oplus3}\oplus L 
\end{equation}
inside $X_4$. In fact, Mukai has remarked on this construction in \cite[Section 8]{Muk16}. Similar to the genus $6$ case, we have $K^*_{V_{22}}=L|_{V_{22}}$ together with a resolution of $L|_{V_{22}}$ on $X_4$ using the locally free objects $\Lambda^i(\E^{\oplus3})^*\otimes L$. Note that the GIT construction of $X_4$ has the same seven unstable Harder-Narasimhan types as $X_3$, with strictly larger $\eta_\lambda$. Teleman quantization allows us to show that all higher cohomology groups of $\Lambda^i(\E^{\oplus3})^*\otimes L$ vanish (in fact, to verify the strict weight inequality, we only need to verify it for $\Lambda^9(\E^{\oplus3})^*\otimes L\cong L^{\otimes(-2)}$ because the weights of $\mathcal E^*$ are nonnegative). Consequently, the restriction morphism $H^0(X_4,L)\rightarrow H^0(V_{22},K^*_{V_{22}})$ is surjective. Now, Mukai's result \cite[Theorem 10]{Muk06} allows us to conclude that general polarized K3 surfaces of genus $12$ can be obtained as zero loci of general global sections of $ \E^{\oplus3}\oplus L $ inside $X_4$.
Finally, routine calculation shows that 
$v(\E|_S)=(3,h,4)$ and $v(\F|_S)=(2,h,6)$, which recover Series~A for $m=4$.

\paragraph{Genus eighteen K3 surfaces inside $X_5$.}
Mukai has shown that a general polarized K3 surface of genus $18$ can be obtained as the zero locus of a general global section of a homogeneous vector bundle over the homogeneous space $\mathrm{OGr}(3,9)$ (see \cite{Muk92}). Here we propose the following construction of projective models inside $X_5$:
we define a vector bundle $\mathcal K$ on $X_5$ as the kernel of the surjective bundle morphism $W^*\otimes\E\rightarrow\F$,
\begin{equation}\label{rem:cut-eighteen}
  0\longrightarrow\mathcal K\longrightarrow W^*\otimes\E
     \longrightarrow\F\longrightarrow0.
\end{equation}
A general polarized K3 surface $S$ of genus $18$ should arise as the zero locus of a general global section of $\E\oplus\mathcal K$ inside $X_5$. We leave the details to future work. Routine calculation shows that $v(\E|_S)=(3,h,6)$ and $v(\F|_S)=(2,h,9)$, which recover Series~A for $m=5$.

\subsection{Series B: \texorpdfstring{$g=10,16$.}{}}\label{g10c:section}
\paragraph{Genus ten K3 surfaces inside $X_3$.}
Mukai has described a general genus $10$ K3 surface as a general codimension 3 linear section of the $G_2$-Grassmannian $\Sigma$ inside $\bp(\mathfrak g_2)$ (see \cite{Muk88}). Recall that this variety $\Sigma$ can be defined as the zero locus of a general global section of $(Q')^*\otimes \sho_{\Gr(2,7)}(1)$, where $Q'$ denotes the tautological quotient bundle over $\Gr(2,\bc^7)$. More precisely, the action of $\GL(\bc^7)$ on the space $H^0(\Gr(2,\bc^7),(Q')^*(1))\cong \Lambda^3(\bc^7)^*$ has an open orbit, and the zero locus of any element in this open orbit is isomorphic to $\Sigma$. The embedding of $\Sigma$ inside $\bp(\mathfrak g_2)$ is simply the embedding of $\Sigma$ into the linear subspace it generates inside the Pl\"ucker projective space $\bp(\Lambda^2 \bc^7)$.

According to \cite{MM24}, the dual of the evaluation morphism $\mathcal F^* \hookrightarrow H^0(X_3,\mathcal F)^*\otimes \sho_{X_3}$ induces an embedding of $X_3$ into $\Gr(2,\mathfrak{sl}(\bc^3))=\Gr(2,8)$, where $\mathfrak{sl}(\bc^3)$ denotes the space of trace-zero $3\times 3$ matrices. Moreover, the embedded image of $X_3$ can be described as the zero locus of a general global section of $Q^*(1)$ inside $\Gr(2,\mathfrak{sl}(\bc^3))$, where $Q$ denotes the tautological quotient bundle over $\Gr(2,8)$. It was explained in \cite{MM24} that the intersection of $X_3\subset \Gr(2,8)$ with a general $\Gr(2,7)\subset \Gr(2,8)$ (i.e. the zero locus of a general global section of $\F$) is equal to a hyperplane section of the $G_2$-Grassmannian $\Sigma\subset \Gr(2,7)$. Consequently, the zero locus of a general global section of $\F\oplus L^{\oplus2}$ is equal to a codimension 3 linear section of $\Sigma$.

However, in this construction using the bundle $\F\oplus L^{\oplus2}$, we only have the freedom to choose two of the three defining equations of the codimension 3 linear section of $\Sigma$ (one of the defining equations $H_0$ has been fixed by the isomorphism $Q^*(1)|_{\Gr(2,7)}=(Q')^*(1)\oplus \sho_{\Gr(2,7)}(1)$). Nevertheless, this drawback does not form an obstruction to obtaining general genus $10$ K3 surfaces: by calculation the $G_2$-orbit of $[H_0]\in \bp(\mathfrak g_2^*)$ inside the dual projective space $\bp(\mathfrak g_2^*)=\bp^{13}$ is of codimension 1 so that a general 2-dimensional linear subspace of $\bp(\mathfrak g_2^*)$ contains an element that is a $G_2$-translate of $[H_0]$. This observation and Mukai's result allow us to conclude that general polarized K3 surfaces of genus $10$ can be obtained as zero loci of general global sections of $ \F\oplus L^{\oplus 2} $ inside $X_3$. Finally, routine calculation shows that 
$v(\E|_S)=(3,h,3)$ and $v(\F|_S)=(2,h,5)$, which recover Series~B for $m=3$.

\paragraph{Genus sixteen K3 surfaces inside $X_4$.}
\label{rem:four-g16}
For $m=4$, the Series~B model is Mukai's original construction in
\cite{Muk16}. Using geometric arguments instead of Teleman quantization, Mukai proved that the zero locus of a general global section of 
\begin{equation}\label{eq:four-g16}
                  \E^{\oplus2}\oplus\F^{\oplus2}
\end{equation}
is a polarized K3 surface of genus $16$, and a general K3 surface of genus $16$ arises in this way. The Mukai vectors of the restricted vector bundles are $v(\E|_S)=(3,h,5)$ and $ \ v(\F|_S)=(2,h,8)$. Note that the moduli space $M_S(3,h,5)$ of stable vector bundles of Mukai vector $(3,h,5)$ plays an important role in the explicit construction of $S^{[2]}$ as a Debarre--Voisin hyper-K\"ahler fourfold (see \cite{Men25}).

\subsection{Series C: \texorpdfstring{$g=21$}{}.}
\label{rem:four-g21}
The projective model of a general genus $21$ K3 surface has been constructed recently in \cite{Men26} in another Kronecker quiver moduli space. Here we propose the following new projective model in $X_4$. Let $\G_4$ be the kernel of the twisted universal representation $\F^*\otimes W^*\otimes L\twoheadrightarrow\E^*\otimes L$. Since $\det \F=\det \E=L$, the bundle $\G_4$ fits into the following short exact sequence:
\begin{equation}\label{eq:four-g21}
 0\longrightarrow\G_4\longrightarrow W^*\otimes\F
 \longrightarrow\Lambda^2\E\longrightarrow0.
\end{equation}
A general polarized K3 surface $S$ of genus $21$ should arise as the zero locus of a general global section of $\G_4^{\oplus 2}$ inside $X_4$. We leave the details to future work. Routine calculation shows that $v(\E|_S)=(3,h,7)$ and $v(\F|_S)=(2,h,10)$. The different feature is that the choice of the rank 2 stable vector bundle $F$ on $S$ in our Series C is arbitrary, whereas the choice of the rank 4 stable vector bundle on $S$ in \cite{Men26} must be a general one.

\appendix
\section{Teleman quantization and Koszul cohomology on \texorpdfstring{$X=X_3$}{X=N(3;2,3)}}\label{sec:prelim}\label{sec:strata}

Throughout this appendix we adopt the notation that $X=X_3$ and $P\subset W$ is a 2-dimensional subspace of the dual arrow space as in
Lemma~\ref{lem:pencil-injective}. The quiver moduli space $X$ is constructed as the GIT quotient of the representation space $\mathbf R=\Hom(U,V)\otimes W$ by $\textbf{G}=(\GL(U)\times\GL(V))/\GG_m$, with $(\dim U,\dim V)=(2,3)$. 

Let $\widetilde{\T}:=[\dots \rightarrow V_{i-1}\rightarrow V_{i}\rightarrow V_{i+1}\rightarrow\dots]$ be a bounded $\textbf{G}$-equivariant complex of finite-dimensional $\textbf{G}$-representations, which can also be viewed as a bounded complex of $\textbf{G}$-equivariant bundles over $\textbf R$. Let $\T=[\dots \rightarrow \T_{i-1}\rightarrow \T_{i}\rightarrow \T_{i+1}\rightarrow\dots]$ be the corresponding complex of descended vector bundles on the GIT quotient $X$.

\paragraph{Teleman quantization.} In order to calculate the hypercohomology of the complex $\T$, we will employ the powerful tool called Teleman quantization (\cite{Teleman}). The application of Teleman quantization to quiver moduli spaces began with \cite{BBFPR}. The setup of applying Teleman quantization to our variety $X$ has been established in \cite[Subsections~2.3 and~3.2]{Men26}, although the cited paper only involves the case where $\T$ is a single vector bundle. We use the notation $\textbf R^{\mathrm{us}}$ to denote the unstable locus $\textbf R-\textbf R^{\mathrm{s}}$. In the slightly more general case where $\T$ is a complex of vector bundles, the exact triangle \cite[(5)]{Men26}
\begin{equation*}
\RG_{[\textbf R^{\mathrm{us}}/\textbf{G}]}([\textbf R/\textbf{G}],\widetilde{\mathcal{T}})
\longrightarrow \RG([\textbf R/\textbf{G}],\widetilde{\mathcal{T}}) 
\longrightarrow \RG(X,\mathcal{T})
\longrightarrow \RG_{[\textbf R^{\mathrm{us}}/\textbf{G}]}([\textbf R/\textbf{G}],\widetilde{\mathcal{T}})[1]
\end{equation*}
and Cousin spectral sequence \cite[(7)]{Men26}
\begin{equation*}
E_1^{p\geq0,q}=H^{p+q}_{Z_{p+1}/Z_{p+2}}([\textbf R/\textbf{G}],\widetilde{\mathcal T})=H^{p+q}_{Z_{p+1}-Z_{p+2}}([\textbf R/\textbf{G}]-Z_{p+2}, \ \widetilde{\mathcal T})\implies H^{p+q}
_{[\textbf R^{\mathrm{us}}/\textbf{G}]}([\textbf R/\textbf{G}], \ \widetilde{\mathcal T})
\end{equation*}
still hold. Recall that the locally closed difference $Z_{p+1}-Z_{p+2}$ appearing on the left-hand side of the Cousin spectral sequence is equal to some $[S_\lambda/\textbf{G}]$, where $\lambda $ is the one-parameter subgroup associated to an unstable Harder--Narasimhan type and $S_\lambda$ is the corresponding stratum in the Harder--Narasimhan stratification.

In \cite{Men26}, the semistable center $Z_\lambda^\circ$ is a specific open subset of the $\lambda$-fixed locus inside $S_\lambda$. Let $c_\lambda$ denote $\mathrm{codim}_\textbf{R}(S_\lambda)$, let $\mathcal{N}_\lambda$ denote $N_{S_\lambda/\textbf{R}}|_{Z_\lambda^\circ}$ and let $\eta_\lambda = \wt_\lambda(\det \mathcal{N}_\lambda^*) > 0$ be the weight of the determinant of the restriction of the conormal bundle with respect to the action of the one-parameter subgroup $\lambda$. The restriction of $\widetilde{\T}$ to $Z_\lambda^\circ$ decomposes as a direct sum of complexes of $\lambda$-subrepresentations $(\widetilde{\mathcal{T}}|_{Z_\lambda^\circ})_\beta$ according to the $\lambda$-weights $\beta\in \bz$.
 The \emph{critical weight subcomplex} on $Z_\lambda^\circ$ is defined to be
\begin{equation*}
\mathcal{C}_\lambda(\mathcal{T}) = (\widetilde{\mathcal{T}}|_{Z_\lambda^\circ})_{\eta_\lambda} \otimes \det\mathcal{N}_\lambda.
\end{equation*}

We denote by $m_\lambda(\mathcal{T})$ the maximal $\lambda$-weight $\beta$ such that $(\widetilde{\mathcal{T}}|_{Z_\lambda^\circ})_\beta\neq 0$.
Similar to \cite[Lemma 2.3]{Men26}, 
if $m_\lambda(\mathcal{T}) \le \eta_\lambda$ on the stratum $S_\lambda$, 
then the left-hand side of the Cousin spectral sequence is isomorphic to 
$H^{p+q-c_\lambda}\bigl([Z_\lambda^\circ/L_\lambda],\,\mathcal{C}_\lambda(\mathcal{T})\bigr)$, where $L_\lambda$ is the Levi subgroup appearing in the Hesselink stratification for GIT quotients (and the cohomology group here is actually the hypercohomology group).

\paragraph{Cohomology on the whole quotient stack.}
In many cases, the group of derived global sections $\RG([\textbf R/\textbf{G}],\widetilde{\mathcal{T}})$ can be shown to vanish by a short argument as follows. We consider the one-parameter subgroup $$\gamma(t)=(t\Id_U,\Id_V),$$ which rescales the source of quiver representations. Note that the torus $\gamma$ acts on the space of degree-$n$ polynomial functions $\Sym^n(U^*\otimes V\otimes W)^*$ on
$\textbf R$ with weight $n$. 

If $V_0$ is a finite-dimensional $\textbf{G}$-representation, then all higher cohomology groups of $V_0$ (viewed as a vector bundle on $[\textbf R/\textbf{G}]$) vanish because $\textbf R$ is affine and $\textbf{G}$ is reductive. Moreover, if all the weights of the $\gamma$-action on $V_0$ are strictly positive, then all cohomology groups of $V_0$ vanish because there are no $\gamma$-invariant (and $\textbf{G}$-invariant) sections of $V_0\otimes \Sym^\bullet (U^*\otimes V\otimes W)^*$.
Consequently, for a bounded $\textbf{G}$-equivariant complex of finite-dimensional representations $\widetilde{\T}=[\dots \rightarrow V_{i-1}\rightarrow V_{i}\rightarrow V_{i+1}\rightarrow\dots]$, its hypercohomology groups on $[\textbf R/\textbf{G}]$ vanish if $\gamma$ acts on every $V_i$ with strictly positive weights, and in this case we have $$\RG(X,\mathcal{T})
\simeq \RG_{[\textbf R^{\mathrm{us}}/\textbf{G}]}([\textbf R/\textbf{G}],\widetilde{\mathcal{T}})[1],$$
by the exact triangle for local cohomology.
\vspace{1.2em} 

The above techniques will be applied to vector bundles $\E,\F,\B_P^*,\Lambda^2\B_P^*$ and so on (in the setting of Section~\ref{g15c:section}). Putting
$\chi=\det V\otimes(\det U)^{-1}$, the dual universal bundles
$\F$ and $\E$ are obtained by descending the $\textbf{G}$-representations $U^*\otimes\chi$ and $V^*\otimes\chi$
respectively. Although $\B_P^*$ is not obtained by descending some $\textbf{G}$-representation, it can nevertheless be exhibited as the descent of a $\textbf{G}$-equivariant complex of representations in degrees $0$ and $1$:
\begin{align}
 \B_P^*&\simeq [\,\F^*\otimes Q_P^*\longrightarrow \E^*\otimes P\,],
       \label{eq:Bstar-refl}\\
 \Lambda^2\B_P^*&\simeq
 [\,\Lambda^2 (\F^*\otimes Q_P^*)\longrightarrow (\F^*\otimes Q_P^*)\otimes (\E^*\otimes P)\longrightarrow
                       \Sym^2(\E^*\otimes P)\,], \label{eq:L2Bstar-refl}
\end{align}
where \eqref{eq:L2Bstar-refl} is obtained by dualizing and taking the second exterior power of the sequence \eqref{eq:res-reflected} and we usually abuse the notation without distinguishing the descended vector bundle $\F$ and the $\textbf{G}$-representation $U^*\otimes\chi$ and so on.


In our setting, there are seven unstable Harder--Narasimhan types, listed as in
Table~\ref{tab:hn-strata} together with the weights of the actions of the corresponding one-parameter subgroups $\lambda$ on $\F^*,\E^*,\det \mathcal F^*=L^{-1}$ and codimensions $c_\lambda$ and critical weights $\eta_\lambda$. 
\begin{table}[htbp]
\centering
\footnotesize
\setlength{\tabcolsep}{5pt}
\begin{tabular}{c|l|r|c|c|r|r}
\toprule
Row & HN type $\tau$ & $c_\lambda$ & $\wt_\lambda(\F^*)$ & $\wt_\lambda(\E^*)$
    & $\wt_\lambda(\det\F^*)$ & $\eta_\lambda$ \\
\midrule
1 & $((1,1),(1,2))$       &  3 & $(5,0)$   & $(5,0,0)$    &  5 &  15 \\
2 & $((2,2),(0,1))$       &  4 & $(5,5)$   & $(5,5,0)$    & 10 &  20 \\
3 & $((2,1),(0,2))$       & 10 & $(20,20)$ & $(20,10,10)$ & 40 & 100 \\
4 & $((1,0),(1,3))$       &  8 & $(30,15)$ & $(15,15,15)$ & 45 & 120 \\
5 & $((1,0),(1,2),(0,1))$ &  9 & $(25,15)$ & $(15,15,10)$ & 40 & 100 \\
6 & $((1,0),(1,1),(0,2))$ & 12 & $(20,15)$ & $(15,10,10)$ & 35 &  90 \\
7 & $((2,0),(0,3))$       & 18 & $(15,15)$ & $(10,10,10)$ & 30 &  90 \\
\bottomrule
\end{tabular}
\caption{Harder-Narasimhan weights}
\label{tab:hn-strata}
\end{table}

\noindent We write $b_\lambda$ for the maximal weight $\max\{\wt_\lambda(\F^*)\}$ appearing in the set $\wt_\lambda(\F^*)$. Observe from Table~\ref{tab:hn-strata} that all weights of $\F^*$ and
$\E^*$ lie in $[0,b_\lambda]$ and
\begin{equation*}
 3b_\lambda\leq\eta_\lambda,
\end{equation*}
 where the strict inequality holds except for the one-parameter subgroup $\lambda$ associated to the Harder--Narasimhan type $
 \tau=((1,1),(1,2)).$

Recall that for a vector bundle $\T$ on $X$, we write
$K_p(\T)=\T\otimes\Lambda^p\B_P^*$, $0\le p\le4$.
 Since $\det\B_P^*\simeq K_X$, Serre duality gives
\begin{equation}\label{eq:serre-duality-X}
 H^q(X,K_p(\T))^*\simeq H^{6-q}(X,K_{4-p}(\T^*)).
\end{equation}


\begin{lemma}\label{lem:strict-normal-koszul}
On the sixfold $X$, the following cohomology groups vanish:
\begin{align}
\RG\bigl(X, \Lambda^p\B_P^*\bigr) &= 0 \qquad\text{for } p = 1, 2, 3, \label{eq:vanish-koszul-O} \\
\RG\bigl(X, \B_P \otimes \Lambda^p\B_P^*\bigr) &= 0 \qquad\text{for } p = 2, 3, 4. \label{eq:vanish-koszul-B}
\end{align}
\end{lemma}

\begin{proof}
First we notice that it suffices to prove the vanishing of \[
\RG(X, \B_P^*), \qquad \RG(X, \B_P^* \otimes \B_P^*), \qquad \RG(X, \B_P \otimes \Lambda^2\B_P^*),
\]
because other vanishing results follow from the above ones by Serre duality and the fact that $\Lambda^2\B_P^*$ is a direct summand of $\B_P^* \otimes \B_P^*$.

All three bundles $\B_P^*, \ \B_P^*\otimes\B_P^*, \ \B_P \otimes \Lambda^2\B_P^*$ are descents of $\textbf{G}$-equivariant complexes of representations by \eqref{eq:Bstar-refl}, \eqref{eq:L2Bstar-refl} and their tensor products. First we notice that their corresponding spaces of derived global sections $\RG([\textbf R/\textbf{G}],-)$ are zero on the whole quotient stack $[\textbf R/\textbf{G}]$ because the one-parameter subgroup $\gamma$ acts with strictly positive weights on every fiber of the corresponding complexes ($\gamma$ acts with weight 3 on $\F^*=U\otimes \det U\otimes \det V^{-1}$ and acts with weight 2 on $\E^*=V\otimes \det U\otimes \det V^{-1}$). As explained before, this implies that $$\RG(X,\mathcal{T})
\simeq \RG_{[\textbf R^{\mathrm{us}}/\textbf{G}]}([\textbf R/\textbf{G}],\widetilde{\mathcal{T}})[1]$$ for $\T\in\{\B_P^*, \ \B_P^*\otimes\B_P^*, \ \B_P \otimes \Lambda^2\B_P^*\}$.
On the other hand, the termwise maximal weights of the actions of $\lambda$ are at most $2b_\lambda<3b_\lambda\leq\eta_\lambda$ for the three bundles under consideration. This implies that the local cohomology groups on the right hand side of the above isomorphism all vanish by Teleman quantization (because the critical weight subcomplexes $\mathcal{C}_\lambda(\mathcal{T}) = (\widetilde{\mathcal{T}}|_{Z_\lambda^\circ})_{\eta_\lambda} \otimes \det\mathcal{N}_\lambda$ are all zero) and finishes the proof.
\end{proof}


Now we calculate the cohomology groups involved in
Lemma~\ref{lem:GF-hom-ext}. Recall that the resolution of $\B_P^*$ was given by taking the dual of the short exact sequence \eqref{eq:res-reflected}:
\begin{equation}\label{resolution_of_BP}
   0\longrightarrow\B_P^*\longrightarrow\F^*\otimes Q_P^*
 \longrightarrow\E^*\otimes P\longrightarrow0,\qquad
 Q_P=(W\otimes P^*)/\bc.\iota_P . 
\end{equation}

\begin{lemma}\label{app:vertex-restriction-terms}
For $\T=\E$ or $\F$, the cohomology groups $\RG(X,K_p(\T))$ vanish for
$p=2,3,4$. For $p=1$, one has
\[
 \RG(X,K_1(\E))=P[-1],\qquad
 \RG(X,K_1(\F))=(\bc.\iota_P)^*[-1].
\]
\end{lemma}
\begin{proof}
For $\T=\E,\F$, the terms of $K_2(\T)$ and $K_1(\T^*)$ (obtained by tensoring $\T,\T^*$ with \eqref{eq:L2Bstar-refl} and \eqref{eq:Bstar-refl} respectively) have strictly positive $\gamma$-weights, which implies that their cohomology groups on the whole quotient stack are zero:
$$\RG([\textbf R/\textbf{G}],\widetilde{K_2(\mathcal{T})})=\RG([\textbf R/\textbf{G}],\widetilde{K_1(\mathcal{T}^*)})=0.$$
On the other hand, the maximal $\lambda$-weights of $K_2(\mathcal T)$ and $K_1(\mathcal T^*)$ are at most $2b_\lambda$: the weights of $\T$ are nonpositive, the weights
of $\T^*$ are at most $b_\lambda$, and each term in
\eqref{eq:Bstar-refl} has maximal weight at most $b_\lambda$.
Thus the vector bundles $K_2(\T)$ and $K_1(\T^*)$ are acyclic by Teleman quantization as in the proof of the last Lemma.
Since $\det\B_P=K_X^{-1}$, Serre duality gives the claim for $p=3$ in the statement of the Lemma.
For $p=4$, the acyclicity statement comes from Serre duality and the semiorthogonality in the full exceptional sequence \eqref{f.e.c.}.

For $p=1$, the statement for $K_1(\E)$ follows from tensoring the short exact sequence \eqref{resolution_of_BP} with $\E$ and using the fact that $\RHom(\F,\E)=0$. Tensoring the same short exact sequence with $\F$ shows that $\RG(X,K_1(\F))$ is quasi-isomorphic to $[Q_P^*\to W^*\otimes P]$ because
$\RHom_X(\E,\F)=W^*[0]$. The unique nonzero differential map in this complex is dual to the surjective map
$W\otimes P^*\twoheadrightarrow Q_P$, which allows us to conclude that $\RG(X,K_1(\F))=\bc[-1].$
\end{proof}


Finally, we analyze the Koszul terms $K_p(\mathcal{T}) = \mathcal{T} \otimes \Lambda^p\B_P^*$ 
for the bundles of homomorphisms
\[
\mathcal{T} \in \bigl\{\SEnd(\E),\, \SEnd(\F),\, \SHom(\E,\F)\bigr\}.
\]
In order to prove the vanishing of their cohomology groups over the whole quotient stack $[\textbf R/\textbf{G}]$, we notice that the $\gamma$-weights of $\mathcal{T}$ and
$\mathcal{T}^*$ lie in the interval $[-1,1]$, while the terms of
\eqref{eq:Bstar-refl} have $\gamma$-weights $3$ or $2$. Thus the termwise $\gamma$-weights are at
least $1$ for $K_1(\mathcal{T})$ and $K_1(\mathcal{T}^*)$, and at least
$3$ for $K_2(\mathcal{T})$. Consequently, we have the vanishing results:
$$\RG([\textbf R/\textbf{G}], \widetilde{K_1(\mathcal T)})=\RG([\textbf R/\textbf{G}], \widetilde{K_1(\mathcal T^*)})=\RG([\textbf R/\textbf{G}], \widetilde{K_2(\mathcal T)})=0.$$

From the perspective of Teleman quantization,
each $\lambda$-weight of $\mathcal{T}$ or $\mathcal{T}^*$ is a difference of two
weights of $\E^*$ or $\F^*$ in $[0,b_\lambda]$. By
\eqref{eq:Bstar-refl} and \eqref{eq:L2Bstar-refl} the maximal weights
of $K_1(\mathcal{T})$ and $K_1(\mathcal{T}^*)$ are at most $2b_\lambda$,
and the maximal weights of $K_2(\mathcal{T})$ are at most $3b_\lambda$.
 Following the same arguments as before, we get the following conclusions:
\begin{enumerate}[(1)]
\item For $p = 1$, the strict inequality $m_\lambda < \eta_\lambda$ holds on all seven unstable strata for both $\mathcal{T} \otimes \B_P^*$ and $\mathcal{T}^* \otimes \B_P^*$. By Teleman quantization and Serre duality \eqref{eq:serre-duality-X}, the bundles $K_1(\mathcal{T})$ and $K_3(\mathcal{T})$ are acyclic for all three choices of $\mathcal{T}$.
\item For $p = 2$, the inequality $m_\lambda(K_2(\mathcal{T})) \le \eta_\lambda$ holds on all seven unstable strata, and the equality can occur only when $\lambda$ is the one-parameter subgroup associated to $
 \tau=((1,1),(1,2)).$
\end{enumerate}


\begin{proposition}\label{prop:critical-residue}
On the sixfold $X = X_3$, the middle Koszul terms $K_2(\mathcal{T}) = \mathcal{T} \otimes \Lambda^2\B_P^*$ have derived global sections
\begin{equation}\label{eq:middle-koszul-hom}
\RG\bigl(X, \SEnd(\E) \otimes \Lambda^2\B_P^*\bigr) = 0, \qquad
\RG\bigl(X, \SHom(\E,\F) \otimes \Lambda^2\B_P^*\bigr) = 0,
\end{equation}
and
\begin{equation}\label{eq:middle-koszul-endF}
\RG\bigl(X, \SEnd(\F) \otimes \Lambda^2\B_P^*\bigr) \simeq \bc^2[-3].
\end{equation}
\end{proposition}

\begin{proof}
For the Harder--Narasimhan type $\tau = ((1,1),(1,2))$, the associated one-parameter subgroup is $\lambda(t) = (\diag(t^3,t^{-2}), \diag(t^3,t^{-2},t^{-2}))\subset \GL(U)\times \GL(V)$.
We write $(a,b)$ for the source and target lines of the $(1,1)$ block, and $(c,D)$ for the source line and target plane of the $(1,2)$ block, as in \cite[proof of Lemma~3.3]{Men26}. The one-parameter subgroup $\lambda$ acts with weights $+3$ on $(a, b)$ and $-2$ on $(c, D)$. 

Note that the fine moduli space of stable representations $a \otimes W^* \to b$ of dimension vector $(1,1)$ is isomorphic to $\bp(W)$ with $\sho_{\bp(W)}(1) = b \otimes a^{-1}$, and the moduli space of stable representations $c \otimes W^* \to D$ of dimension vector $(1,2)$ is isomorphic to $\Gr(2,W) \simeq \bp(W^*)$ with tautological rank-two subbundle $\mathcal{S} = D^* \otimes c \subset W \otimes \sho_{\bp(W^*)}$ and $\det\mathcal{S} \simeq \sho_{\bp(W^*)}(-1)$. By \cite[Remark 2.5]{Men26}, we only need to calculate the hypercohomology of the descended critical weight subcomplexes on the product $\bp(W)\times \bp(W^*)$.


The action of the one-parameter subgroup $\lambda$ on the one-dimensional representation $\chi = \det(V) \otimes \det(U)^{-1} = b \otimes \det(D) \otimes a^{-1} \otimes c^{-1}$ has weight $-2$, so the restrictions of the dual universal bundles $\F = U^* \otimes \chi$ and $\E = V^* \otimes \chi$ decompose into direct summands of weights $0$ and $-5$:
\[
\F|_{Z^\circ_\lambda} = \underbrace{(c^{-1} \otimes \chi)}_{\text{weight } 0} \oplus \underbrace{(a^{-1} \otimes \chi)}_{\text{weight } -5}, \qquad
\E|_{Z^\circ_\lambda} = \underbrace{(D^* \otimes \chi)}_{\text{weight } 0} \oplus \underbrace{(b^{-1} \otimes \chi)}_{\text{weight } -5}.
\]
Consequently, the maximal weight subcomplex of $\B_P^*|_{Z^\circ_\lambda} = [\F^* \otimes Q_P^* \to \E^* \otimes P]|_{Z^\circ_\lambda}$ has $\lambda$-weight $+5$ and is given as follows:
\begin{equation}\label{eq:Bstar-weight5}
\begin{aligned}
\bigl(\B_P^*|_{Z^\circ_\lambda}\bigr)_5 &= (a^{-1} \otimes \chi)^{-1} \otimes \bigl[Q_P^* \otimes \sho_{\bp(W)} \longrightarrow P \otimes (b \otimes a^{-1})\bigr] \\
&= a^2 \otimes c \otimes b^{-1} \otimes (\det D)^{-1} \otimes \bigl[Q_P^* \otimes \sho_{\bp(W)} \xrightarrow{\ \phi_P\ } P \otimes \sho_{\bp(W)}(1)\bigr].
\end{aligned}
\end{equation}
We claim that the morphism above $\phi_P : Q_P^* \otimes \sho_{\bp(W)} \to P \otimes \sho_{\bp(W)}(1)$ on $\bp(W)$ is surjective at every point $[t] \in \bp(W)$ ($0 \neq t \in W$). Indeed, the fiberwise transpose of $\phi_P$ at $[t]$ is the map $ \bc. t \otimes P^* \to Q_P = (W \otimes P^*)/\bc.\iota_P$. If a nonzero tensor $t \otimes p^* \in W \otimes P^*$ is mapped to zero in $Q_P$, then it must be a nonzero scalar multiple of $\iota_P \in W \otimes P^*$, which is impossible since $t \otimes p^*$ has rank $1$ whereas the inclusion tensor $\iota_P$ has rank $2$. Thus $\phi_P$ is everywhere surjective on $\bp(W)$, and its kernel $K_P := \ker(\phi_P)$ is a rank-three vector bundle on $\bp(W)$ fitting into the following short exact sequence
\begin{equation}\label{eq:KP-seq}
0 \longrightarrow K_P \longrightarrow Q_P^* \otimes \sho_{\bp(W)} \xrightarrow{\ \phi_P\ } P \otimes \sho_{\bp(W)}(1) \longrightarrow 0.
\end{equation}
Taking the second exterior power of \eqref{eq:Bstar-weight5} therefore yields the following formula for the weight $10$ subcomplex of $\Lambda^2\B_P^*|_{Z^\circ_\lambda}$:
\begin{equation}\label{eq:L2Bstar-weight10}
\bigl(\Lambda^2\B_P^*|_{Z^\circ_\lambda}\bigr)_{10} \simeq a^4 \otimes c^2 \otimes b^{-2} \otimes (\det D)^{-2} \otimes \Lambda^2 K_P.
\end{equation}

\noindent Meanwhile, the formula \cite[(4)]{Men26} gives (see also \cite[proof of Lemma~3.3]{Men26})
\begin{equation}\label{eq:detN-row1}
\det\N_\lambda \simeq a^{-5} \otimes b^2 \otimes c^{-1} \otimes (\det D)^2.
\end{equation}
 Multiplying \eqref{eq:L2Bstar-weight10} and \eqref{eq:detN-row1} together yields
$$
\bigl(\Lambda^2\B_P^*|_{Z^\circ_\lambda}\bigr)_{10} \otimes \det\N_\lambda \simeq a^{-1} \otimes c \otimes \Lambda^2 K_P.
$$
The maximal weight pieces of the restrictions of $\SEnd(\E)$, $\SEnd(\F)$ and $\SHom(\E,\F)$ to $Z^\circ_\lambda$ are $b \otimes D^*$, $a \otimes c^{-1}$ and $b \otimes c^{-1}$ respectively. Tensoring these maximal weight pieces with the above formula yields the critical weight subbundles $\C_\lambda(K_2(\mathcal{T})) = (\widetilde{K_2(\mathcal{T})}|_{Z^\circ_\lambda})_{15} \otimes \det\N_\lambda$ on $\bp(W) \times \bp(W^*)$:
\begin{equation}\label{eq:critical-table-X}
\begin{array}{c|c}
\toprule
\mathcal{T} & \text{Critical weight subbundle } \C_\lambda(K_2(\mathcal{T})) \text{ on } \bp(W) \times \bp(W^*) \\
\midrule
\SEnd(\E) & \Lambda^2 K_P(1) \boxtimes \mathcal{S} \\
\SEnd(\F) & \Lambda^2 K_P \boxtimes \sho_{\bp(W^*)} \\
\SHom(\E,\F) & \Lambda^2 K_P(1) \boxtimes \sho_{\bp(W^*)} \\
\bottomrule
\end{array}
\end{equation}
where 
we used $(b \otimes D^*) \otimes (a^{-1} \otimes c) = (b \otimes a^{-1}) \boxtimes (D^* \otimes c) = \sho_{\bp(W)}(1) \boxtimes \mathcal{S}$.

To compute the cohomology of the bundles in \eqref{eq:critical-table-X}, note from \eqref{eq:KP-seq} that $\det K_P \simeq \sho_{\bp(W)}(-2)$, so $\Lambda^2 K_P \simeq K_P^*(-2)$. Using the dual sequence of \eqref{eq:KP-seq}, we can show that $\Lambda^2 K_P(1)$ is acyclic on $\bp(W)$, whereas
\[
\RG\bigl(\bp(W), \Lambda^2 K_P\bigr) \simeq P^*[-1] \simeq \bc^2[-1].
\]
By the Künneth formula on $\bp(W) \times \bp(W^*)$, the critical weight subbundles $\C_\lambda(K_2(\SEnd(\E)))$ and $\C_\lambda(K_2(\SHom(\E,\F)))$ are acyclic, whereas $\RG(\bp(W) \times \bp(W^*), \C_\lambda(K_2(\SEnd(\F)))) \simeq \bc^2[-1]$. Teleman quantization now yields \eqref{eq:middle-koszul-hom} and \eqref{eq:middle-koszul-endF} (note that the degree shift is equal to $[1-c_\lambda]=[-2]$).
\end{proof}

For $\mathcal{T} \in \bigl\{\SEnd(\E),\, \SEnd(\F),\, \SHom(\E,\F)\bigr\}$, we have shown the acyclicity of $K_1(\T),K_3(\T)$ and the calculation of cohomology groups of $K_2(\T)$ has been done in the previous Proposition. Since $\det\B_P^*=K_X$, Serre duality reduces the calculation of $\RG(X,K_4(\T))$ to the cohomology $\RG(X,\T^*)$. Both $\RG(X,K_0(\T))=\RG(X,\T)$ and $\RG(X,\T^*)$ are already known in \eqref{eq:ambient-ef-coh}.
Combining these results, the nonzero parts of the $E_1$-page
of \eqref{eq:koszul-ss} for these $\T$ are therefore
\begin{equation}\label{eq:E1-table}
\begin{array}{c|ccc}
 \toprule
 \T & E_1^{0,0} & E_1^{-2,3} & E_1^{-4,6}\\ \midrule
 \SEnd(\E)&\bc&0&\bc\\
 \SEnd(\F)&\bc&\bc^2&\bc\\
 \SHom(\E,\F)&W^*&0&0.\\ \bottomrule
\end{array}
\end{equation}

\phantomsection
\addcontentsline{toc}{section}{References}
\bibliographystyle{alpha}
\bibliography{bibliography}
\texttt{jmeng.maths@gmail.com} \\
Center for Complex Geometry, Institute for Basic Science (IBS), Daejeon 34126, Republic of Korea.
\end{document}